\documentclass[11pt]{amsart}
\usepackage[T1]{fontenc}
\usepackage[utf8]{inputenc}
\usepackage[british]{babel}
\usepackage[margin=1in]{geometry}
\usepackage{amsmath,amssymb,amsthm,mathtools}
\usepackage{palatino,euler,microtype}

\usepackage{graphicx,placeins,booktabs}
\usepackage{xcolor}
\definecolor{darkblue}{rgb}{0,0,0.7}
\definecolor{darkred}{rgb}{0.7,0,0}
\usepackage[numbers]{natbib}
\usepackage[pagebackref]{hyperref}
\renewcommand*{\backrefalt}[4]{\relax
  \let\backreftwosep\backrefsep
  \let\backreflastsep\backrefsep
  \ifnum#1>0\relax#2.\fi}
\hypersetup{colorlinks=true,linkcolor=darkred,citecolor=darkblue,urlcolor=darkblue,
  pdfauthor={Horacio Leyva and Jesús F. Espinoza},
  pdftitle={Differentiable bounded feedback from control Lyapunov functions under asymmetric and one-sided input constraints}}
\DeclareMathOperator{\sgn}{sgn}
\DeclareMathOperator{\diag}{diag}
\DeclareMathOperator{\spec}{spec}
\newcommand{\R}{\mathbb{R}}

\newcommand{\abs}[1]{\lvert #1\rvert}
\newcommand{\defi}[1]{\textit{\color{blue}#1}}

\theoremstyle{plain}
\newtheorem{theorem}{Theorem}[section]
\newtheorem{lemma}[theorem]{Lemma}
\newtheorem{proposition}[theorem]{Proposition}
\newtheorem{corollary}[theorem]{Corollary}
\newtheorem{definition}[theorem]{Definition}
\newtheorem{remark}[theorem]{Remark}

\numberwithin{equation}{section}
\title[Differentiability of bounded feedback]{Differentiable bounded feedback from control Lyapunov functions under asymmetric and one-sided input constraints}

\author[H. Leyva]{Horacio Leyva}
\author[J. F. Espinoza]{Jes\'us F. Espinoza}
\address{Departamento de Matem\'aticas, Universidad de Sonora, Hermosillo, Sonora, M\'exico}
\email[Horacio Leyva]{horacio.leyva@unison.mx}
\email[Jes\'us F. Espinoza]{jesusfrancisco.espinoza@unison.mx}
\date{}


\newcommand{\resultref}[2]{\hyperref[#2]{#1\ref*{#2}}}
\newcommand{\resultpartref}[3]{\hyperlink{part.#2.#3}{#1\ref*{#2}(#3)}}
\newcommand{\clfmark}[2]{\raisebox{1em}[0pt][0pt]{\hypertarget{#1}{}}#2}
\newcommand{\partmark}[2]{\clfmark{part.#1.#2}{(#2)}}
\newcommand{\partref}[2]{\hyperlink{part.#1.#2}{(#2)}}
\newcommand{\proofref}[1]{\hyperref[#1]{\proofname}}
\begin{document}
\begin{abstract}
We characterize continuous differentiability for a family of explicit bounded feedback laws constructed from a control Lyapunov function $V$. The scalar input is subject to possibly asymmetric or one-sided bounds. Let $a=L_fV$ and $b=L_gV$ denote the Lie derivatives of $V$ along the drift and input vector fields, respectively. We consider feedback laws whose exponential term involves $|b|^m$ with $m>1$. If $a$ and $b$ are of class $C^1$, the feedback is of class $C^1$ if and only if the quotient $\max\{a,0\}/b$, extended by zero where $b=0$, is of class $C^1$.

Suppose that $V$ is of class $C^2$, that $P=\nabla^2 V(0)$ is positive definite and that $g(0)\ne0$. Write $A=Df(0)$ and assume that $d^TPAd<0$ for every nonzero $d$ with $g(0)^TPd=0$. In dimension at least two, the feedback is differentiable at the origin if and only if $A^TP+PA\preceq0$. Differentiability at the origin need not extend to any neighbourhood of it.

For two-sided bounds, we add a correction to a nominal $C^1$ feedback that vanishes at the origin and takes values in the interior of the input interval. If $P$ satisfies a strict Lyapunov inequality for the nominal closed-loop linearization, the resulting law preserves the prescribed local feedback gain and renders the origin locally exponentially stable.
\end{abstract}

\maketitle

\section{Introduction}\label{sec:intro}

Consider the \defi{control-affine system}
\begin{equation}\label{eq:affine}
\dot{x}=f(x)+g(x)u,
\end{equation}
where $f,g\colon\Omega\to\R^{n}$ are of class $C^{1}$ on an open set $\Omega\subseteq\R^{n}$ containing the origin, $f(0)=0$, and the scalar input is constrained to an interval
\begin{equation}\label{eq:input-set}
u\in U:=[-r^{-},r^{+}],\qquad r^{-},r^{+}\geq0,\qquad r^{-}+r^{+}>0.
\end{equation}
The interval may be symmetric, asymmetric, or \defi{one-sided}. When $r^{-}=0$, only nonnegative inputs are \defi{admissible}. The zero input keeps the system at the equilibrium and lies on the boundary of $U$. This case models an actuator that can push but cannot pull.

Artstein's theorem \cite{artstein1983} relates stabilizability to the existence of a \defi{control Lyapunov function} (CLF). For smooth data and unconstrained inputs, Sontag's universal formula \cite{sontag1989} gives a feedback that is smooth away from the origin. Its extension by zero is continuous at the origin if and only if the CLF has the \defi{small control property} (SCP). Explicit constructions for constrained inputs cover the unit ball \cite{lin1991}, open intervals of positive controls \cite{lin1994,lin1995}, Minkowski balls \cite{malisoff2000}, and various compact convex or polytopic control sets \cite{suarez2001,suarez2002,curtis2003,satoh2008,solisdaun2010,leyva2023}. Sol\'{\i}s-Daun gives an admissible law for a class of strictly convex sets containing zero in their interior \cite{solisdaun2013part1}. For general compact convex sets with zero in their interior, his approximation can exceed the bounds slightly \cite{solisdaun2015part2}. When zero lies on the boundary, his construction with at most one positive input component allows a small excess over the bounds on components that can take either sign \cite{solisdaun2016}.

For scalar inputs, Leyva and Sol\'{\i}s-Daun \cite{leyva2009} treat closed asymmetric intervals, including $[0,r^{+}]$. Related formulas for hyperboxes (Cartesian products of intervals) allow input components of either sign and components restricted to nonnegative values \cite{leyva2013,leyva2014}. Restrictions on linear systems with positive controls were studied in \cite{saperstone1971,brammer1972}. See \cite{smirnov1996} for first-order conditions at a control value on the boundary of the admissible set and \cite{kolmanovsky2024} for a variational approach to one-sided constraints. Other constructions use continuous piecewise affine feedback on a triangulation \cite{steentjes2021}, combine stabilization with safety constraints \cite{ong2019}, or obtain smooth controllers by strictly convex optimization \cite{mestres2026}.

Ong et al.~\cite[Theorem~V.4]{ong2026} give conditions for continuity at the origin of a weighted centroid of the scalar controls satisfying a Lyapunov inequality. Continuity at the equilibrium leaves open the question of differentiability there. For a linear system with a quadratic CLF, Sontag's formula is positively homogeneous of degree one in the state. Such a map is differentiable at the origin precisely when it is linear, a condition that can fail. For unconstrained linear systems, Bongard and Lohmann \cite[Proposition~1]{bongard2025} recover the linear quadratic regulator from a Riccati-based CLF using a Sontag-type formula. A locally Lipschitz feedback gives uniqueness of closed-loop solutions. If the feedback is of class $C^{1}$ on a neighbourhood of the equilibrium, the closed-loop vector field is of class $C^{1}$ there, and the time derivative of the input is continuous along trajectories in that neighbourhood. A Hurwitz closed-loop Jacobian then implies local exponential stability.

This paper studies the regularity of an explicit family of bounded feedback laws for the constraint \eqref{eq:input-set}. Let $V$ be a CLF and write $a=L_{f}V$ and $b=L_{g}V$. Set $r(x)=r^{-}$ if $b(x)\geq0$ and $r(x)=r^{+}$ if $b(x)<0$. Then $\mu=\abs{b}\,r$ is the largest reduction in $\dot V$ relative to its zero-input value $a$. Where $\mu>0$ the feedback is
\begin{equation}\label{eq:intro-family}
u_{k}=-r\,\sgn(b)\Bigl[1-\lambda\exp\Bigl(\frac{\log\lambda}{\lambda}-k\abs{b}^{m}r\Bigr)\Bigr],\qquad \lambda=1-\frac{a_{+}}{\mu},
\end{equation}
and $u_{k}=0$ elsewhere. Here $a_{+}=\max\{a,0\}$, $k>0$ is a gain, and $m\geq1$. For $m=1$, \eqref{eq:intro-family} is the scalar case of the hyperbox formula of Leyva, Sol\'{\i}s-Daun and Su\'{a}rez \cite[Theorem~14]{leyva2013}. For every $m\geq1$, the gap between $a+bu_k$ and the minimum $a-\mu$ of $\dot V$ decays exponentially in $k$, uniformly on compact subsets of $\{\mu>0\}$. We study how replacing $\abs{L_{g}V}$ by $\abs{L_{g}V}^{m}$ in the exponent affects regularity.

For smooth data, the bounded formulas of Lin and Sontag \cite{lin1991,lin1995} yield smooth feedback away from the origin. Suppose $a,b\in C^1(\Omega)$ and $m>1$. Then $u_k$ is of class $C^1$ near each nonzero point of $\{b=0\}$. The use of $a_+$ in \eqref{eq:intro-family} makes $u_k$ independent of $a$ where $a\leq0$ and prevents differentiability at every regular zero of $a$ with $\mu>0$ (\resultref{Corollary~}{thm:c1-primitive}). \resultref{Remark~}{rem:regularisation} shows how to regularize $a_+/\mu$ near these zeros. Under the hypotheses of \partref{sec:intro}{iii} below, $u_k$ and its regularization have the same first-order term at the origin, independent of $k$.

\begin{enumerate}
\item[(i)] Each feedback takes values in $U$ and decreases $V$ strictly away from the origin. As $k\to\infty$, $u_k$ converges pointwise to the minimizing control selected in \resultref{Lemma~}{thm:saturated-min} (\resultref{Theorem~}{thm:basic}). Continuity at the origin is equivalent to the SCP (\resultref{Theorem~}{thm:continuity}). Let $a,b\in C^1(\Omega)$. At a regular point $x_0\ne0$ of $\{b=0\}$, the law with $m=1$ is differentiable exactly when the two bounds agree there. For $m>1$ it is of class $C^1$ near $x_0$ (\resultref{Proposition~}{thm:exponent}).
\item[(ii)] Suppose $a,b\in C^1(\Omega)$ and $m>1$. The feedback is of class $C^1$ on $\Omega$ if and only if the function $w$, equal to $a_+/b$ where $b\ne0$ and to zero elsewhere, belongs to $C^1(\Omega)$ (\resultref{Theorem~}{thm:c1}). The criterion applies to every $k>0$ and every pair of bounds for which $V$ is a CLF.
\item[\partmark{sec:intro}{iii}] Let $V\in C^2(\Omega)$ have positive definite Hessian $P$ at the origin and let $g(0)\ne0$. Write $A=Df(0)$, $Q(d)=d^TPAd$, and $\ell(d)=g(0)^TPd$. Assume $Q(d)<0$ for all nonzero $d\in\ker\ell$. For $m>1$ the feedback is locally Lipschitz near the origin. Its one-sided directional derivative at the origin in the direction $d$ is $-2Q(d)/\ell(d)$ when $Q(d)>0$ and zero when $Q(d)\le0$. If $n\ge2$, it is differentiable at the origin exactly when $A^TP+PA\preceq0$ (\resultref{Theorem~}{thm:equilibrium}). For one-sided bounds the latter inequality is necessary for $V$ to be a CLF.
\item[(iv)] For \defi{two-sided bounds}, let $u_0\in C^1(\Omega)$ take values in the interior of the interval and satisfy $u_0(0)=0$. We write $u=u_0(x)+v$ and apply \eqref{eq:intro-family} to the correction $v$. The resulting law $u$, which we call the \defi{feedback recentred at $u_0$}, is admissible and gives $\dot V<0$ throughout $\Omega\setminus\{0\}$ (\resultref{Theorem~}{thm:recentred}). Under the hypotheses of \partref{sec:intro}{iii}, with $m>1$ and $n\ge2$, let $J_0=A+g(0)\nabla u_0(0)^T$. Then $u$ is differentiable at the origin exactly when $J_0^TP+PJ_0\preceq0$. Strict negativity gives local exponential stability and $\nabla u(0)=\nabla u_0(0)$. If in addition $u_0,b,r^\pm\in C^q$ for an integer $1\le q<m$, then $u$ is of class $C^q$ near the origin (\resultref{Theorem~}{thm:recentred-equilibrium}). For the \defi{nominal law} $u_0=\varsigma(-\kappa b)$ with the \defi{saturation function} $\varsigma$ defined in \eqref{eq:logistic}, \resultref{Lemma~}{thm:critical-slope} determines the smallest gain $\kappa\ge0$ for which $J_0^TP+PJ_0\preceq0$.
\item[(v)] For $V\in C^2(\Omega)$, if an admissible feedback $u$ is differentiable at the origin, satisfies $u(0)=0$, and gives $\dot V\le0$ near the origin, then $Q\le0$ on $\ker\ell$. For a one-sided interval $u$ has a local extremum at zero, so its gradient vanishes there and the closed-loop Jacobian equals $A$ (\resultref{Proposition~}{thm:necessity}).
\end{enumerate}

The damping law $u=-L_{g}V$ is classical for systems whose drift does not increase $V$ \cite{jurdjevic1978,sepulchre1997}. Its bounded variants are studied in \cite{solisdaun2018}. Combining a local controller with one valid on a larger region is the subject of \cite{prieur2001,andrieu2010}. For unconstrained inputs, Benachour, Stein Shiromoto and Andrieu \cite[Theorem~1]{benachour2014} characterize global asymptotic stabilization with a prescribed stabilizing feedback gain for the linearization by the existence of a proper $C^2$ CLF whose Hessian at the origin satisfies a strict Lyapunov inequality for that gain. Section~\ref{sec:recentring} compares our law with the pointwise minimum-norm correction \cite{freeman1996} to a nominal input and gives the scalar projection in closed form. Under the negativity assumption on $\ker\ell$ in \partref{sec:intro}{iii}, we compute the one-sided directional derivative of the recentred feedback and identify the nominal gains for which it depends linearly on the direction.

For $m>1$ the scalar system and the circle in Section~\ref{sec:examples} admit globally $C^1$ feedback of the form \eqref{eq:intro-family} with nonnegative input. The other two examples have unstable linearizations at the target equilibrium, the upright position of a pendulum and the middle equilibrium in a model of the hypothalamic--pituitary--adrenal (HPA) axis \cite{andersen2013,doban2018}. For the gains chosen there, the feedback \eqref{eq:intro-family} is locally Lipschitz near the equilibrium, but its one-sided directional derivative there depends nonlinearly on the direction. The recentred law is of class $C^1$ near the equilibrium and gives local exponential stability. For each model we give an explicit sublevel set of $V$ contained in the region of attraction under both laws.

Sections~\ref{sec:prelim} and~\ref{sec:family} introduce the setting and the feedback family. Sections~\ref{sec:continuity} and~\ref{sec:c1} address continuity, local Lipschitz continuity and differentiability. Section~\ref{sec:recentring} treats nominal feedback, Section~\ref{sec:examples} presents the examples and Section~\ref{sec:conclusions} concludes. The GitHub repository contains interactive simulations and the supplementary Python scripts that reproduce the numerical comparisons and figures.\footnote{\,\begin{tabular}[t]{@{}l@{\hspace{.8em}}l@{}}
GitHub repository & \url{https://github.com/Nonlinear-Control-Systems/bounded-clf-feedback}\\
Interactive simulations & \url{https://nonlinear-control-systems.github.io/bounded-clf-feedback/}
\end{tabular}}

\section{Setting and preliminaries}\label{sec:prelim}

For stabilization at the origin, $\Omega\subseteq\R^{n}$ is an open set containing the origin, $f,g\in C^{1}(\Omega,\R^{n})$, and $f(0)=0$. Euclidean norms are denoted by $\abs{\cdot}$, the open ball of radius $\varrho$ centred at $x$ by $B_{\varrho}(x)$, and $\varphi_{+}:=\max\{\varphi,0\}$ is the positive part of a real function $\varphi$. In higher regularity statements, $q$ denotes a positive integer. For symmetric matrices, $\prec$ and $\preceq$ refer to the order of quadratic forms, and the same symbols are used for quadratic forms.

Section~\ref{sec:recentring} requires constraint intervals whose endpoints depend on the state. We therefore work from the outset with a pair of \defi{bounds}
\begin{equation}\label{eq:bounds}
r^{-},r^{+}\in C^{1}(\Omega),\qquad r^{\pm}\geq0,\qquad U(x):=[-r^{-}(x),r^{+}(x)],
\end{equation}
and assume that each of $r^{-}$ and $r^{+}$ either vanishes identically or is positive everywhere, and that they do not both vanish identically. The pair is \defi{two-sided} if both bounds are positive and \defi{one-sided} otherwise. The constant bounds of \eqref{eq:input-set} are the case of main interest.

\begin{definition}\label{def:clf}
A function $V\in C^{1}(\Omega)$ is a \defi{control Lyapunov function} (CLF) for \eqref{eq:affine} on $\Omega$ with respect to the bounds \eqref{eq:bounds} if $V(0)=0$, $V(x)>0$ for $x\in\Omega\setminus\{0\}$, and
\begin{equation}\label{eq:clf-condition}
\min_{u\in U(x)}\nabla V(x)\cdot\bigl(f(x)+g(x)u\bigr)<0,\qquad x\in\Omega\setminus\{0\}.
\end{equation}
It has the \defi{small control property} (SCP) if for every $\varepsilon>0$ there is $\delta>0$ such that for every $x\in\Omega$ with $0<\abs{x}<\delta$ there is $u\in U(x)$ with $\abs{u}<\varepsilon$ and $\nabla V(x)\cdot(f(x)+g(x)u)<0$.
\end{definition}

For $V\in C^{1}(\Omega)$ let
\begin{equation}\label{eq:ab-def}
a:=L_{f}V=\nabla V\cdot f,\qquad b:=L_{g}V=\nabla V\cdot g,
\end{equation}
so that $\dot V=a+bu$ along \eqref{eq:affine}. If $V(0)=0$ and $V>0$ elsewhere, then $\nabla V(0)=0$ and $a(0)=b(0)=0$. We define
\begin{equation}\label{eq:r-def}
r(x):=
\begin{cases}
r^{-}(x), & b(x)\geq0,\\
r^{+}(x), & b(x)<0,
\end{cases}
\qquad
\mu(x):=\abs{b(x)}\,r(x),
\end{equation}
and the sets
\begin{equation}\label{eq:DS-def}
D:=\{x\in\Omega:\mu(x)>0\},\qquad S:=\Omega\setminus D,\qquad D^{\pm}:=D\cap\{\pm b>0\}.
\end{equation}
For $b(x)\ne0$, $r(x)$ is the magnitude of the endpoint of $U(x)$ that minimizes $b(x)u$. When $b(x)=0$, we set $r(x)=r^-(x)$ by convention. The function $\mu=b_{+}r^{-}+(-b)_{+}r^{+}$ is continuous, so $D$ is open and $S$ is closed in $\Omega$. By definition, $\{b=0\}\subseteq S$. If $r^{-}\equiv0$, then $\{b>0\}\subseteq S$ as well and $D^{+}=\emptyset$.

\begin{lemma}\label{thm:saturated-min}
For every $x\in\Omega$,
\begin{equation}\label{eq:saturated-min}
\min_{u\in U(x)}\{a(x)+b(x)u\}=a(x)-\mu(x),
\end{equation}
and the minimum is attained at $u_{\mathrm{op}}(x):=-r(x)\sgn b(x)$, where $\sgn0=0$. If $b(x)=0$, every admissible input minimizes $\dot V$, and we select $u_{\mathrm{op}}(x)=0$. Consequently, a function $V\in C^{1}(\Omega)$ with $V(0)=0$ and $V>0$ on $\Omega\setminus\{0\}$ is a CLF if and only if $a-\mu<0$ on $\Omega\setminus\{0\}$. In that case $a<0$ on $S\setminus\{0\}$.
\end{lemma}

\begin{proof}[\proofref{thm:saturated-min}]
If $b(x)\ne0$, the minimum of $b(x)u$ on $U(x)$ is $-\mu(x)$, attained at $-r^-(x)$ for $b(x)>0$ and at $r^+(x)$ for $b(x)<0$. If $b(x)=0$, then $b(x)u=0=-\mu(x)$ for all $u$. The remaining assertions follow from $\mu=0$ on $S$.
\end{proof}

Thus $\mu(x)$ is the maximum reduction in $\dot V$ relative to zero input. The minimizing control $u_{\mathrm{op}}$ is discontinuous at each point of $\{b=0\}$ in the closure of $D$. We approximate $u_{\mathrm{op}}$ by a family of feedback laws and study their continuity, local Lipschitz continuity and differentiability. For this purpose we define
\begin{equation}\label{eq:h-w-def}
h(x):=\frac{a_{+}(x)}{\mu(x)}\quad (x\in D),
\qquad
w(x):=
\begin{cases}
\dfrac{a_{+}(x)}{b(x)}, & b(x)\neq0,\\[6pt]
0, & b(x)=0.
\end{cases}
\end{equation}
If $V$ is a CLF, then $0\leq h<1$ on $D$ and $h=\abs{w}/r$ there, by \resultref{Lemma~}{thm:saturated-min}; moreover $w=0$ on $S\setminus\{0\}$, because $a<0$ there.

In this paper, a feedback $u\colon\Omega\to\R$ is \defi{admissible} if $u(x)\in U(x)$ for all $x$. It defines the closed-loop system $\dot x=f(x)+g(x)u(x)$. When $u$ is continuous, solutions exist but need not be unique; all statements below refer to every maximal solution. Stability, asymptotic stability, and exponential stability of the origin are understood in the usual sense. We use Lyapunov's direct method in the following form, which does not require uniqueness; see \cite{bacciotti2005}.

\begin{lemma}\label{thm:lyapunov}
Let $F\in C^{0}(\Omega,\R^{n})$ with $F(0)=0$, and let $V\in C^{1}(\Omega)$ satisfy $V(0)=0$, $V>0$ on $\Omega\setminus\{0\}$, and $\nabla V\cdot F<0$ on $\Omega\setminus\{0\}$. Then the origin is asymptotically stable for $\dot x=F(x)$. Moreover, if $c>0$ and the connected component $K_{c}$ of $\{x\in\Omega:V(x)\leq c\}$ containing the origin is compact, then every solution starting in $K_{c}$ is defined on $[0,\infty)$, remains in $K_{c}$, and converges to the origin. If $\Omega=\R^{n}$ and $V$ is proper, that is, $V(x)\to\infty$ as $\abs{x}\to\infty$, every solution converges to the origin.
\end{lemma}

\begin{proof}[\proofref{thm:lyapunov}]
Along a solution, $V(x(t))$ is nonincreasing, so a solution starting in $K_{c}$ remains in $\{V\leq c\}$ and, since its trajectory is connected, in $K_{c}$; since $K_{c}$ is compact, the solution is defined for all $t\geq0$. Let $V_{\infty}:=\lim_{t\to\infty}V(x(t))$. If $V_{\infty}>0$, the solution stays in the compact set $K_{c}\cap\{V\geq V_{\infty}\}$, on which $\nabla V\cdot F\leq-\eta<0$, and $V(x(t))\leq V(x(0))-\eta t$ gives a contradiction; hence $V(x(t))\to0$ and $x(t)\to0$. Finally, if $\overline{B}_{\varepsilon}(0)\subset\Omega$ and $0<c<\min\{V(x):\abs{x}=\varepsilon\}$, then $K_{c}\subset B_{\varepsilon}(0)$ is compact and contains a ball $B_{\delta}(0)$, which gives stability and attractivity. If $\Omega=\R^{n}$ and $V$ is proper, the first part of the argument applies with $K_{c}$ replaced by the compact set $\{V\leq V(x(0))\}$.
\end{proof}

\section{The feedback family}\label{sec:family}

Let $V$ be a CLF for \eqref{eq:affine} on $\Omega$ with respect to the bounds \eqref{eq:bounds}, and let $a$, $b$, $r$, $\mu$, $D$, $S$, $h$ be as in Section~\ref{sec:prelim}. Fix $m\geq1$ and $k>0$, and set
\begin{equation}\label{eq:lambda-z}
\lambda:=1-h\quad\text{on }D,
\qquad
z:=\abs{b}^{m}r\quad\text{on }\Omega.
\end{equation}
The feedback is
\begin{equation}\label{eq:control}
u_{k}(x):=
\begin{cases}
-r(x)\sgn\bigl(b(x)\bigr)\Bigl[1-\lambda(x)\exp\Bigl(\dfrac{\log\lambda(x)}{\lambda(x)}-k\,z(x)\Bigr)\Bigr], & x\in D,\\[8pt]
0, & x\in S.
\end{cases}
\end{equation}
When the dependence on the \defi{exponent} matters we write $u_{k,m}$. Formula \eqref{eq:control} can be organized through the functions
\begin{equation}\label{eq:psi-theta}
\psi(\eta):=(1-\eta)^{1+\frac{1}{1-\eta}},\qquad
\Theta(\eta,\zeta):=1-\psi(\eta)e^{-k\zeta},
\end{equation}
which are real-analytic for $\eta<1$ and $\zeta\in\R$: indeed,
\begin{equation}\label{eq:control-branches}
u_{k}=-r^{-}\,\Theta\Bigl(\frac{w}{r^{-}},z\Bigr)\quad\text{on }D^{+},
\qquad
u_{k}=r^{+}\,\Theta\Bigl(-\frac{w}{r^{+}},z\Bigr)\quad\text{on }D^{-}.
\end{equation}

\begin{lemma}\label{thm:psi}
The function $\psi$ is strictly decreasing on $[0,1)$, $\psi(0)=1$, $\psi(\eta)\to0$ as $\eta\to1^{-}$, $\psi(\eta)<1-\eta$ for $0<\eta<1$, and $\psi(\eta)=1-2\eta+\tfrac12\eta^{3}+O(\eta^{4})$ as $\eta\to0$. Consequently $\Theta(0,0)=0$, $\partial_{\eta}\Theta(0,0)=2$, $\partial_{\zeta}\Theta(0,0)=k$,
\begin{equation}\label{eq:theta-partials}
\partial_{\eta}\Theta(\eta,\zeta)=-\psi'(\eta)e^{-k\zeta}>0,\qquad
\partial_{\zeta}\Theta(\eta,\zeta)=k\psi(\eta)e^{-k\zeta}>0\qquad(0\leq\eta<1,\ \zeta\in\R),
\end{equation}
and $0<\Theta(\eta,\zeta)<1$ for $0\leq\eta<1$ and $\zeta>0$.
\end{lemma}

\begin{proof}[\proofref{thm:psi}]
With $\lambda=1-\eta\in(0,1]$ one has $\log\psi=(1+1/\lambda)\log\lambda$ and $\frac{d}{d\lambda}\log\psi=(1+\lambda-\log\lambda)/\lambda^{2}>0$, so $\psi$ increases with $\lambda$. The limits are immediate, $\psi(\eta)=\lambda\cdot\lambda^{1/\lambda}<\lambda$ for $0<\lambda<1$, and the expansion follows from $\log\psi=-2\eta-2\eta^{2}-\tfrac{13}{6}\eta^{3}+O(\eta^{4})$. The statements on $\Theta$ follow by differentiation.
\end{proof}

\begin{theorem}\label{thm:basic}
Let $V$ be a CLF for \eqref{eq:affine} on $\Omega$ with respect to the bounds \eqref{eq:bounds}, and let $m\geq1$, $k>0$.
\begin{enumerate}
\item[\partmark{thm:basic}{a}] The feedback $u_{k}$ is admissible. More precisely, $u_{k}=0$ on $S$, $-r^{-}<u_{k}<0$ on $D^{+}$, and $0<u_{k}<r^{+}$ on $D^{-}$.
\item[\partmark{thm:basic}{b}] For every $x\in D$, with $\tau_{k}:=\log\lambda/\lambda-kz$,
\begin{equation}\label{eq:decrease}
a+bu_{k}=a-\mu+(\mu-a_{+})e^{\tau_{k}},
\end{equation}
and $a(x)+b(x)u_{k}(x)<0$ for every $x\in\Omega\setminus\{0\}$.
\item[\partmark{thm:basic}{c}] The quantity $\Delta_{k}:=(a+bu_{k})-(a-\mu)=(\mu-a_{+})e^{\tau_{k}}$ satisfies $0<\Delta_{k}<\mu-a_{+}$ on $D$, is strictly decreasing in $k$, and tends to $0$ as $k\to\infty$. Equivalently, $u_{k}(x)\to u_{\mathrm{op}}(x)$ as $k\to\infty$ for every $x\in D$, while $u_{k}=u_{\mathrm{op}}=0$ on $S$.
\item[\partmark{thm:basic}{d}] If $u_{k}$ is continuous on $\Omega$, the origin is asymptotically stable for the closed loop, and every solution starting in a compact component $K_{c}$ of a sublevel set of $V$, as in \resultref{Lemma~}{thm:lyapunov}, converges to the origin. If $\Omega=\R^{n}$ and $V$ is proper, the origin is globally asymptotically stable.
\end{enumerate}
\end{theorem}

\begin{proof}[\proofref{thm:basic}]
\partref{thm:basic}{a} On $D$, $0\leq h<1$ and $z>0$, so the bracket in \eqref{eq:control} equals $\Theta(h,z)\in(0,1)$ by \resultref{Lemma~}{thm:psi}; the factor $-r\sgn b$ equals $-r^{-}$ on $D^{+}$ and $r^{+}$ on $D^{-}$.

\partref{thm:basic}{b} On $D$, $bu_{k}=-\mu(1-\lambda e^{\tau_{k}})$ and $\mu\lambda=\mu-a_{+}$, which is \eqref{eq:decrease}. If $a\geq0$ the right-hand side equals $(a-\mu)(1-e^{\tau_{k}})<0$, because $a<\mu$ and $\tau_{k}<0$; if $a<0$ it equals $a-\mu(1-e^{\tau_{k}})<0$. On $S\setminus\{0\}$, $u_{k}=0$ and $a<0$ by \resultref{Lemma~}{thm:saturated-min}.

\partref{thm:basic}{c} On $D$, $\mu-a_{+}=\mu\lambda>0$ and $\tau_{k}<0$ is strictly decreasing in $k$ with limit $-\infty$. The convergence of $u_{k}$ follows from $bu_{k}=-\mu+\Delta_{k}$ and $b\neq0$ on $D$.

\partref{thm:basic}{d} The vector field $F=f+gu_{k}$ is continuous, vanishes at the origin, and satisfies $\nabla V\cdot F=a+bu_{k}<0$ on $\Omega\setminus\{0\}$ by \partref{thm:basic}{b}; apply \resultref{Lemma~}{thm:lyapunov}.
\end{proof}

The difference between the achieved and minimum values of $\dot V$ is $\Delta_{k}=(a+bu_k)-(a-\mu)$. By \eqref{eq:decrease}, $0\leq\Delta_{k}\leq\mu e^{-kz}$ on $D$, with equality in the upper bound wherever $a\leq0$. On every nonempty compact set $C\subset D$ it therefore satisfies $\sup_{C}\Delta_{k}\leq(\max_{C}\mu)e^{-k\min_{C}z}$. Since $z$ is continuous and positive on $D$, $\min_{C}z>0$ and $\Delta_k$ tends to zero uniformly on $C$ as $k\to\infty$.

Where $a\leq0$, the feedback depends on the state only through $b$ and the bounds.

\begin{lemma}\label{thm:damping}
Define $\delta_{k}\colon\Omega\to\R$ by
\begin{equation}\label{eq:damping}
\delta_{k}:=-r\,\sgn(b)\bigl[1-\exp\bigl(-k\abs{b}^{m}r\bigr)\bigr].
\end{equation}
\begin{enumerate}
\item[\partmark{thm:damping}{a}] If $V$ is a CLF, then $u_{k}(x)=\delta_{k}(x)$ at every $x\in\Omega$ with $a(x)\leq0$.
\item[\partmark{thm:damping}{b}] Let $q\geq1$ be an integer, $b,r^{\pm}\in C^{q}(\Omega)$, and $m>q$. Then $\delta_{k}\in C^{q}(\Omega)$, and all its partial derivatives of orders $1,\dots,q$ vanish on $\{b=0\}$.
\item[\partmark{thm:damping}{c}] Let $m=1$ and $b\in C^{1}(\Omega)$. Then $\delta_{k}$ is locally Lipschitz, and for every compact $C\subset\Omega$ there is a constant $c_{C}$ such that $\abs{\delta_{k}+k\,r^{2}b}\leq c_{C}\,b^{2}$ on $C$.
\end{enumerate}
\end{lemma}

\begin{proof}[\proofref{thm:damping}]
\partref{thm:damping}{a} On $D$, $a\leq0$ gives $h=0$, $\lambda=1$, and \eqref{eq:control} reduces to \eqref{eq:damping}. On $S$, $u_{k}=0$, and $\delta_{k}=0$ because $b=0$ or $r=0$.

\partref{thm:damping}{b} Let $e(t):=(1-e^{-t})/t$, $e(0):=1$, which is an entire function, and $b_{\pm}:=(\pm b)_{+}$. Then
\begin{equation}\label{eq:damping-smooth}
\delta_{k}=-k\,(r^{-})^{2}\,e\bigl(k\,b_{+}^{m}r^{-}\bigr)\,b_{+}^{m}+k\,(r^{+})^{2}\,e\bigl(k\,b_{-}^{m}r^{+}\bigr)\,b_{-}^{m}.
\end{equation}
Since $m>q$, the function $t\mapsto t_{+}^{m}$ is of class $C^{q}$ on $\R$ and its derivatives of orders $0,\dots,q$ vanish at $t=0$. By the chain rule, $b_{\pm}^{m}\in C^{q}(\Omega)$ and their partial derivatives of orders $0,\dots,q$ vanish on $\{b=0\}$; by the Leibniz rule the same holds for the two products in \eqref{eq:damping-smooth}.

\partref{thm:damping}{c} Formula \eqref{eq:damping-smooth} with $m=1$ exhibits $\delta_{k}$ as a combination of products of locally Lipschitz functions, namely the $C^{1}$ functions $(r^{\pm})^{2}$, the functions $b_{\pm}$, and the compositions $e(k\,b_{\pm}r^{\mp})$. Since $e(t)=1+O(t)$ and $(r^{-})^{2}b_{+}-(r^{+})^{2}b_{-}=r^{2}b$, the estimate follows.
\end{proof}

The next result describes the effect of the exponent at regular points of the \defi{switching surface} $\{b=0\}$ away from the origin.

\begin{proposition}\label{thm:exponent}
Let $V$ be a CLF with $a,b\in C^{1}(\Omega)$, and let $x_{0}\in\Omega\setminus\{0\}$ satisfy $b(x_{0})=0$ and $\nabla b(x_{0})\neq0$.
\begin{enumerate}
\item[\partmark{thm:exponent}{a}] If $m>1$, then $u_{k,m}$ is of class $C^{1}$ on a neighbourhood of $x_{0}$ and $\nabla u_{k,m}(x_{0})=0$.
\item[\partmark{thm:exponent}{b}] If $m=1$ and $d\in\R^{n}$ satisfies $\nabla b(x_{0})\cdot d>0$, then
\begin{equation*}
\lim_{t\to0^{+}}\frac{u_{k,1}(x_{0}+td)}{t}=-k\,r^{-}(x_{0})^{2}\,\nabla b(x_{0})\cdot d,
\qquad
\lim_{t\to0^{-}}\frac{u_{k,1}(x_{0}+td)}{t}=-k\,r^{+}(x_{0})^{2}\,\nabla b(x_{0})\cdot d .
\end{equation*}
Hence $u_{k,1}$ is differentiable at $x_{0}$ if and only if $r^{-}(x_{0})=r^{+}(x_{0})$.
\end{enumerate}
\end{proposition}

\begin{proof}[\proofref{thm:exponent}]
Since $\mu(x_{0})=0$ and $x_{0}\neq0$, \resultref{Lemma~}{thm:saturated-min} gives $a(x_{0})<0$, so $a<0$ on a neighbourhood $N$ of $x_{0}$ and $u_{k,m}=\delta_{k}$ on $N$ by \resultpartref{Lemma~}{thm:damping}{a}. Part \partref{thm:exponent}{a} is \resultpartref{Lemma~}{thm:damping}{b} with $q=1$. For \partref{thm:exponent}{b}, \resultpartref{Lemma~}{thm:damping}{c} gives $u_{k,1}(x)=-k\,r(x)^{2}b(x)+O(\abs{x-x_{0}}^{2})$ on $N$, and $b(x_{0}+td)=t\,\nabla b(x_{0})\cdot d+o(t)$ is positive for small $t>0$ and negative for small $t<0$, so that $r(x_{0}+td)$ tends to $r^{-}(x_{0})$ and to $r^{+}(x_{0})$, respectively. If the two values differ, the two limits differ and $u_{k,1}$ is not differentiable at $x_{0}$. If they coincide, then $r(x)^{2}\to r^{-}(x_{0})^{2}$ as $x\to x_{0}$ and $u_{k,1}(x)=-k\,r^{-}(x_{0})^{2}\,\nabla b(x_{0})\cdot(x-x_{0})+o(\abs{x-x_{0}})$.
\end{proof}

At regular zeros of $b$ away from the origin, unequal bounds preclude differentiability for $m=1$. For $m>1$ the gradient vanishes there even if the bounds differ. We next examine how the regularity of $w$ affects that of $u_k$.

\section{Continuity and Lipschitz continuity}\label{sec:continuity}

The feedback vanishes wherever $b=0$. At such a point away from the origin, the CLF inequality gives $a<0$, so $u_k=\delta_k$ nearby. At the origin, however, $a(0)=0$. A similar question arises along the entire target circle in Section~\ref{sec:example-circle}.

We use $Z$ for the target in both cases. For a CLF, $Z=\{0\}$ and $a,b$ are the Lie derivatives in \eqref{eq:ab-def}. For the circle, the domain $\Omega$ excludes the origin. In either case, we define $w$ and $u_k$ by the same formulas in terms of $a$, $b$ and the bounds.

\begin{theorem}\label{thm:continuity}
Let $a,b$ be continuous on an open set $\Omega\subseteq\R^n$, with bounds as in \eqref{eq:bounds}, and let $Z\subseteq\Omega$ be relatively closed. Suppose that $b=0$ on $Z$ and $a<\mu$ on $\Omega\setminus Z$. For $m\geq1$ and $k>0$ the following statements hold.
\begin{enumerate}
\item[\partmark{thm:continuity}{a}] $u_{k}$ and $w$ are continuous on $\Omega\setminus Z$.
\item[\partmark{thm:continuity}{b}] The following are equivalent: $u_{k}$ is continuous on $\Omega$; $w$ is continuous on $\Omega$; for every $x_{0}\in Z\cap\partial D$, $w(x)\to0$ as $x\to x_{0}$ within $D$; for every such $x_{0}$, $h(x)\to0$ as $x\to x_{0}$ within $D$.
\item[\partmark{thm:continuity}{c}] If $Z=\{0\}$ and $a=L_fV$, $b=L_gV$ for a CLF $V$, the conditions in \partref{thm:continuity}{b} hold if and only if $V$ has the SCP.
\end{enumerate}
\end{theorem}

\begin{proof}[\proofref{thm:continuity}]
\partref{thm:continuity}{a} Since $D$ is disjoint from $Z$, we have $0\leq h<1$ on $D$, where both functions are continuous by their formulas. Near a point of $S\setminus Z$ one has $a<0$, hence $w=0$ and $u_{k}=\delta_{k}$ by \eqref{eq:control}. The function $\delta_k$ is continuous where $b\ne0$ and satisfies $\abs{\delta_k}\leq k r^2\abs{b}^m$, which gives continuity also where $b=0$.

\partref{thm:continuity}{b} By the sign conditions on the bounds in \eqref{eq:bounds}, the relative boundary of $D$ lies in $\{b=0\}$. Both functions vanish on $Z\subseteq S$, and at interior points of $S$ they vanish locally; by \partref{thm:continuity}{a}, continuity on $\Omega$ is therefore a question at the points $x_{0}\in Z\cap\partial D$ and for limits within $D$. On a neighbourhood of $x_{0}$ the bounds that are not identically zero lie between two positive constants $r_{\ast}\leq r^{\ast}$. Since $h=\abs{w}/r$ on $D$, the limits $w\to0$ and $h\to0$ are equivalent. By \eqref{eq:control-branches}, $\abs{u_{k}}=r\,\Theta(h,z)$ on $D$, and $z(x)\to0$ as $x\to x_{0}$. If $h\to0$, then $\Theta(h,z)\to\Theta(0,0)=0$ and $u_{k}\to0$. Conversely, if $u_{k}\to0$, then $1-\psi(h)\leq\Theta(h,z)\leq\abs{u_{k}}/r_{\ast}\to0$, and $h\to0$ by \resultref{Lemma~}{thm:psi}.

\partref{thm:continuity}{c} Let $V$ have the SCP, and let $\varepsilon$, $\delta$ be as in \resultref{Definition~}{def:clf}. If $x\in D$, $0<\abs{x}<\delta$, and $a(x)\geq0$, choose $u\in U(x)$ with $\abs{u}<\varepsilon$ and $a(x)+b(x)u<0$; then $\abs{b(x)}\abs{u}>a(x)$ and $\abs{w(x)}<\varepsilon$. If $a(x)<0$, then $w(x)=0$. Hence $w\to0$ at the origin. Conversely, if $u_k$ is continuous at the origin, then $u_k(x)\to u_k(0)=0$. By \resultpartref{Theorem~}{thm:basic}{a} and \resultpartref{Theorem~}{thm:basic}{b}, the choice $u=u_k(x)$ gives the SCP.
\end{proof}

\subsection*{Local analysis at the equilibrium}
We return to \eqref{eq:affine} with $0\in\Omega$. To determine when $V$ is a CLF near the origin, we first study its Lie derivatives without assuming the CLF inequality. Let $V\in C^{2}(\Omega)$ satisfy $V(0)=0$, $V>0$ on $\Omega\setminus\{0\}$, and
\begin{equation}\label{eq:nondegenerate}
P:=\nabla^{2}V(0)\succ0,\qquad A:=Df(0),\qquad g_{0}:=g(0)\neq0.
\end{equation}
Thus $V$ has a nondegenerate minimum at the origin. We write the state as $y$ and set
\begin{equation}\label{eq:Q-ell-def}
Q(y):=y^{T}PAy,\qquad \ell(y):=g_{0}^{T}Py .
\end{equation}
Since $\nabla V(y)=Py+o(\abs{y})$, $f(y)=Ay+o(\abs{y})$, and $g(y)=g_{0}+O(\abs{y})$,
\begin{equation}\label{eq:ab-expansions}
a(y)=Q(y)+o(\abs{y}^{2}),\qquad b(y)=\ell(y)+o(\abs{y}),\qquad
\nabla a(y)=O(\abs{y}),\qquad \nabla b(y)=O(1)
\end{equation}
as $y\to0$. For the next two results we assume that $Q$ is negative definite on $\ker\ell$, that is,
\begin{equation}\label{eq:kernel-condition}
Q(y)<0\qquad\text{for all } y\in\ker\ell\setminus\{0\}.
\end{equation}
Condition \eqref{eq:kernel-condition} is vacuous for $n=1$.

\begin{lemma}\label{thm:kernel-lemma}
Assume \eqref{eq:nondegenerate} and \eqref{eq:kernel-condition}. Then there exist $\varrho>0$ and $C_{\ast}>0$, with $\overline B_{\varrho}(0)\subset\Omega$, such that for $0<\abs{y}<\varrho$:
\begin{enumerate}
\item[\partmark{thm:kernel-lemma}{a}] $a(y)\geq0$ implies $\abs{y}\leq C_{\ast}\abs{b(y)}$, and $Q(y)\geq0$ implies $\abs{y}\leq C_{\ast}\abs{\ell(y)}$;
\item[\partmark{thm:kernel-lemma}{b}] $b(y)=0$ implies $a(y)<0$;
\item[\partmark{thm:kernel-lemma}{c}] $a_{+}(y)\leq C_{\ast}\abs{y}\,\abs{b(y)}$, hence $\abs{w(y)}\leq C_{\ast}\abs{y}$;
\item[\partmark{thm:kernel-lemma}{d}] $\abs{\nabla w(y)}\leq C_{\ast}$ whenever $a(y)>0$, and $w$ is Lipschitz on $B_{\varrho}(0)$.
\end{enumerate}
\end{lemma}

\begin{proof}[\proofref{thm:kernel-lemma}]
\partref{thm:kernel-lemma}{a} If the first assertion fails for every choice of the constants, there are $y_{j}\to0$, $y_{j}\neq0$, with $a(y_{j})\geq0$ and $b(y_{j})/\abs{y_{j}}\to0$. Passing to a subsequence, $y_{j}/\abs{y_{j}}\to v$ with $\abs{v}=1$, and \eqref{eq:ab-expansions} gives $\ell(v)=0$ and $Q(v)=\lim a(y_{j})/\abs{y_{j}}^{2}\geq0$, contradicting \eqref{eq:kernel-condition}. The assertion for $Q$ and $\ell$ follows in the same way, or by homogeneity and compactness.

\partref{thm:kernel-lemma}{b} This is a consequence of \partref{thm:kernel-lemma}{a}.

\partref{thm:kernel-lemma}{c} If $a(y)>0$, then $a(y)\leq C\abs{y}^{2}$ by \eqref{eq:ab-expansions} and $\abs{y}\leq C_{\ast}\abs{b(y)}$ by \partref{thm:kernel-lemma}{a}; enlarge $C_{\ast}$.

\partref{thm:kernel-lemma}{d} On the open set $\{a>0\}\cap B_{\varrho}(0)$, which is contained in $\{b\neq0\}$, $w=a/b$ and
\begin{equation*}
\nabla w=\frac{\nabla a}{b}-\frac{a\,\nabla b}{b^{2}},
\qquad
\Bigl|\frac{\nabla a}{b}\Bigr|\leq\frac{C\abs{y}}{\abs{b}}\leq CC_{\ast},
\qquad
\Bigl|\frac{a\,\nabla b}{b^{2}}\Bigr|\leq\frac{C\abs{y}^{2}}{b^{2}}\leq CC_{\ast}^{2},
\end{equation*}
by \eqref{eq:ab-expansions} and \partref{thm:kernel-lemma}{a}. Enlarging $C_{\ast}$, $\abs{\nabla w}\leq C_{\ast}$ there. Moreover $w$ is continuous on $B_{\varrho}(0)$, by \partref{thm:kernel-lemma}{b} and \partref{thm:kernel-lemma}{c}, and it vanishes on $\{a\leq0\}$. Given $y,y'\in B_{\varrho}(0)$, the function $\varphi(t):=w(y+t(y'-y))$ is continuous on $[0,1]$, vanishes on the closed set $\mathcal T$ where $a\leq0$, and satisfies $\abs{\varphi'}\leq C_{\ast}\abs{y'-y}$ on $[0,1]\setminus\mathcal T$. If $[0,1]\cap\mathcal T=\emptyset$ the mean value theorem gives $\abs{\varphi(1)-\varphi(0)}\leq C_{\ast}\abs{y'-y}$. Otherwise, let $t_{0}$ and $t_{1}$ be the smallest and the largest element of $\mathcal T$; then $\varphi(t_{0})=\varphi(t_{1})=0$, $\abs{\varphi(0)}\leq C_{\ast}t_{0}\abs{y'-y}$, and $\abs{\varphi(1)}\leq C_{\ast}(1-t_{1})\abs{y'-y}$, which gives the same bound.
\end{proof}

\begin{proposition}\label{thm:local-clf}
Assume \eqref{eq:nondegenerate} and \eqref{eq:kernel-condition}.
\begin{enumerate}
\item[\partmark{thm:local-clf}{a}] If the bounds are two-sided, there is $\varrho>0$ such that $V$ is a CLF on $B_{\varrho}(0)$ with the SCP.
\item[\partmark{thm:local-clf}{b}] If $r^{-}\equiv0$ and $a<0$ on $\{b>0\}\cap B_{\varrho_{0}}(0)$ for some $\varrho_{0}>0$, the same conclusion holds for some $\varrho\leq\varrho_{0}$; the symmetric statement holds if $r^{+}\equiv0$.
\end{enumerate}
In both cases $u_{k}$ is continuous on $B_{\varrho}(0)$ for all $k>0$, $m\geq1$, and the origin is asymptotically stable for the closed loop.
\end{proposition}

\begin{proof}[\proofref{thm:local-clf}]
Let $\varrho$, $C_{\ast}$ be as in \resultref{Lemma~}{thm:kernel-lemma}, and let $0<\abs{y}<\varrho$. If $\mu(y)=0$ and $b(y)=0$, then $a(y)<0$ by \resultpartref{Lemma~}{thm:kernel-lemma}{b}; if $\mu(y)=0$ and $b(y)\neq0$, which occurs only in case \partref{thm:local-clf}{b}, then $a(y)<0$ by hypothesis once $\varrho\leq\varrho_{0}$. If $\mu(y)>0$, then $a(y)-\mu(y)\leq\abs{b(y)}\,(C_{\ast}\abs{y}-r(y))<0$ after shrinking $\varrho$ so that $C_{\ast}\varrho$ is smaller than the infimum over $B_{\varrho}(0)$ of the bounds that are not identically zero. Hence $V$ is a CLF on $B_{\varrho}(0)$. The SCP and the remaining claims follow from \resultpartref{Lemma~}{thm:kernel-lemma}{c}, \resultref{Theorem~}{thm:continuity}, and \resultpartref{Theorem~}{thm:basic}{d}.
\end{proof}

\begin{proposition}\label{thm:lipschitz}
In the setting of \resultref{Theorem~}{thm:continuity}, let $a,b\in C^1(\Omega)$, $m\geq1$ and $k>0$.
\begin{enumerate}
\item[\partmark{thm:lipschitz}{a}] $u_{k}$ and $w$ are locally Lipschitz on $\Omega\setminus Z$.
\item[\partmark{thm:lipschitz}{b}] If $w$ is locally Lipschitz on $\Omega$, so is $u_{k}$.
\item[\partmark{thm:lipschitz}{c}] If $Z=\{0\}$, $a=L_fV$ and $b=L_gV$ for $V\in C^2(\Omega)$ as in \eqref{eq:nondegenerate}, and \eqref{eq:kernel-condition} holds, then $u_{k}$ is locally Lipschitz on $\Omega$, and the closed-loop system has unique solutions.
\end{enumerate}
\end{proposition}

\begin{proof}[\proofref{thm:lipschitz}]
\partref{thm:lipschitz}{a} On $D$, $w$ is the quotient of the locally Lipschitz function $a_{+}$ by the nonvanishing $C^{1}$ function $b$, $z$ is locally Lipschitz, and $\Theta$ is smooth; hence $u_{k}$ is locally Lipschitz on $D$ by \eqref{eq:control-branches}. Near a point of $S\setminus Z$, $w=0$ and $u_{k}=\delta_{k}$, which is locally Lipschitz by \resultref{Lemma~}{thm:damping}.

\partref{thm:lipschitz}{b} Fix $x_{0}\in\Omega$. Since $w$ is continuous and vanishes on $S$, and the bounds that are not identically zero are bounded below by a positive constant near $x_{0}$, there are a convex neighbourhood $N$ of $x_{0}$ with compact closure in $\Omega$ and $\eta\in(0,1)$ such that $h=\abs{w}/r\leq1-\eta$ on $N\cap D$ and $w$ is Lipschitz on $N$. Let $\chi(s):=\min\{s,1-\eta\}$ and define on $N$
\begin{equation*}
\Phi^{+}:=-r^{-}\,\Theta\bigl(\chi(\abs{w}/r^{-}),\abs{b}^{m}r^{-}\bigr),\qquad
\Phi^{-}:=r^{+}\,\Theta\bigl(\chi(\abs{w}/r^{+}),\abs{b}^{m}r^{+}\bigr),
\end{equation*}
with the convention that $\Phi^{+}:=0$ if $r^{-}\equiv0$ and $\Phi^{-}:=0$ if $r^{+}\equiv0$. Both functions are Lipschitz on $N$ and vanish on $N\cap\{b=0\}$, and $u_{k}=\Phi^{+}$ on $N\cap\{b>0\}$, $u_{k}=\Phi^{-}$ on $N\cap\{b<0\}$, $u_{k}=0$ on $N\cap\{b=0\}$. If two points of $N$ lie on opposite sides of $\{b=0\}$, the segment joining them contains a point where $b=0$, and the two Lipschitz estimates through that point combine. Hence $u_{k}$ is Lipschitz on $N$.

\partref{thm:lipschitz}{c} By \resultpartref{Lemma~}{thm:kernel-lemma}{d} and part \partref{thm:lipschitz}{a}, $w$ is locally Lipschitz on $\Omega$; apply \partref{thm:lipschitz}{b}.
\end{proof}

\section{Differentiability}\label{sec:c1}

For $m>1$, continuous differentiability of $u_{k}$ on $\Omega$ is equivalent to that of $w$ in \eqref{eq:h-w-def}. The proof uses the following elementary gluing lemma.

\begin{lemma}\label{thm:gluing}
Let $S\subset\Omega$ be closed in $\Omega$ and $D:=\Omega\setminus S$. Let $R\in C^{0}(\Omega)\cap C^{1}(D)$ vanish on $S$, and suppose that $\nabla R(x)\to0$ as $x\to x_{0}$ within $D$, for every $x_{0}\in S\cap\overline D$. Then $R\in C^{1}(\Omega)$ and $\nabla R=0$ on $S$.
\end{lemma}

\begin{proof}[\proofref{thm:gluing}]
Only points $x_{0}\in S\cap\overline D$ need attention. Given $\varepsilon>0$, choose $\delta>0$ with $B_{\delta}(x_{0})\subset\Omega$ and $\abs{\nabla R}\leq\varepsilon$ on $D\cap B_{\delta}(x_{0})$. For $x\in D\cap B_{\delta}(x_{0})$ let $t^{\ast}$ be the largest $t\in[0,1]$ with $x^{\ast}:=x_{0}+t(x-x_{0})\in S$; then $t^{\ast}<1$, the open segment from $x^{\ast}$ to $x$ lies in $D$, and the mean value theorem gives $\abs{R(x)}=\abs{R(x)-R(x^{\ast})}\leq\varepsilon\abs{x-x_{0}}$. The same estimate is trivial for $x\in S$. Thus $R$ is differentiable at $x_{0}$ with zero gradient, and $\nabla R$ is continuous at $x_{0}$ by hypothesis.
\end{proof}

\begin{theorem}\label{thm:c1}
In the setting of \resultref{Theorem~}{thm:continuity}, let $a,b\in C^1(\Omega)$, $m>1$ and $k>0$. Then $u_{k}\in C^{1}(\Omega)$ if and only if $w\in C^{1}(\Omega)$. In that case
\begin{equation}\label{eq:gradient-on-S}
\nabla u_{k}(x)=-2\nabla w(x)\qquad\text{for every } x\in S.
\end{equation}
\end{theorem}

\begin{proof}[\proofref{thm:c1}]
\emph{\clfmark{proofstep.c1.1}{Step 1}: regularity on $D$.} On $D^{+}$, \eqref{eq:control-branches} expresses $u_{k}/r^{-}$ as an analytic function of $w/r^{-}$ and $z$, with $r^{-},z\in C^{1}$. Conversely, since $\partial_{\eta}\Theta>0$ by \eqref{eq:theta-partials}, the implicit function theorem recovers $w/r^{-}$ as a smooth function of $u_{k}/r^{-}$ and $z$. The same holds on $D^{-}$. Thus $u_{k}\in C^{1}(D)$ if and only if $w\in C^{1}(D)$.

\emph{Step 2: points of $S\setminus Z$.} Near such a point $w=0$ and $u_{k}=\delta_{k}$, which is of class $C^{1}$ with zero gradient on $\{b=0\}$ by \resultpartref{Lemma~}{thm:damping}{b}.

\emph{Step 3: sufficiency.} Assume $w\in C^{1}(\Omega)$. Then $u_{k}$ is continuous by \resultref{Theorem~}{thm:continuity}, and $R:=u_{k}+2w$ is continuous on $\Omega$, vanishes on $S$, and is of class $C^{1}$ on $D$. On $D^{+}$, writing $\Theta$, $\partial_{\eta}\Theta$, $\partial_{\zeta}\Theta$ for the values at $(w/r^{-},z)$,
\begin{equation}\label{eq:grad-uk-plus}
\nabla u_{k}=-\Theta\,\nabla r^{-}-\partial_{\eta}\Theta\Bigl(\nabla w-\frac{w}{r^{-}}\nabla r^{-}\Bigr)-r^{-}\,\partial_{\zeta}\Theta\,\nabla z .
\end{equation}
Let $x\to x_{0}\in S\cap\overline D$ within $D^{+}$. Then $w\to0$, $z\to0$, $\Theta\to0$, $\partial_{\eta}\Theta\to2$, $\partial_{\zeta}\Theta\to k$, $\nabla w(x)\to\nabla w(x_{0})$, and $\nabla z=m\,b^{m-1}r^{-}\nabla b+b^{m}\nabla r^{-}\to0$ because $m>1$; hence $\nabla R=\nabla u_{k}+2\nabla w\to0$. The computation on $D^{-}$ is analogous. By \resultref{Lemma~}{thm:gluing}, $R\in C^{1}(\Omega)$ with $\nabla R=0$ on $S$, so $u_{k}=R-2w\in C^{1}(\Omega)$ and \eqref{eq:gradient-on-S} holds.

\emph{Step 4: necessity.} Assume $u_{k}\in C^{1}(\Omega)$. Then $w\in C^{1}(D)$ by \hyperlink{proofstep.c1.1}{Step~1}, $w$ is continuous on $\Omega$ by \resultref{Theorem~}{thm:continuity}, and $w=0$ near $S\setminus Z$. Solving \eqref{eq:grad-uk-plus} for $\nabla w$ and letting $x\to x_{0}\in S\cap\overline D$ within $D^{+}$ shows that $\nabla w(x)\to-\tfrac12\nabla u_{k}(x_{0})$, and the same holds on $D^{-}$. Therefore $R':=w+\tfrac12u_{k}$ satisfies the hypotheses of \resultref{Lemma~}{thm:gluing}, and $w=R'-\tfrac12u_{k}\in C^{1}(\Omega)$.
\end{proof}

The criterion of \resultref{Theorem~}{thm:c1} is the same for every gain, every exponent $m>1$, and every pair of bounds \eqref{eq:bounds} for which $a<\mu$ on $\Omega\setminus Z$. It can be restated in terms of $a$ and $b$ as follows.

\begin{corollary}\label{thm:c1-primitive}
Under the hypotheses of \resultref{Theorem~}{thm:c1}, take $Z=\{0\}$. Then $u_{k}\in C^{1}(\Omega)$ if and only if
\begin{enumerate}
\item[\partmark{thm:c1-primitive}{i}] $\nabla a(x)=0$ at every point $x\in D$ with $a(x)=0$, and
\item[\partmark{thm:c1-primitive}{ii}] $w$ is differentiable on a neighbourhood of the origin and $\nabla w(x)\to\nabla w(0)$ as $x\to0$.
\end{enumerate}
\end{corollary}

\begin{proof}[\proofref{thm:c1-primitive}]
A zero $x_0$ of $a$ is regular if $\nabla a(x_0)\ne0$ and critical if $\nabla a(x_0)=0$. Since $w=0$ near $S\setminus\{0\}$ and $w=a_{+}/b$ on $D$, \resultref{Theorem~}{thm:c1} reduces the criterion to \partref{thm:c1-primitive}{ii} and $a_{+}\in C^{1}(D)$. At a critical zero $x_{0}\in D$ of $a$, $0\leq a_{+}(x)\leq\abs{a(x)}=o(\abs{x-x_{0}})$ gives $\nabla a_{+}(x_{0})=0$. Under \partref{thm:c1-primitive}{i} every zero in $D$ is critical, so $\nabla a_{+}=\mathbf{1}_{\{a>0\}}\nabla a$ throughout $D$. This gradient is continuous because $\nabla a$ is continuous and vanishes at every zero of $a$ in $D$. Conversely, at a regular zero $x_{0}\in D$ the one-sided derivatives of $a_{+}$ along $\nabla a(x_{0})$ differ.
\end{proof}

Condition \partref{thm:c1-primitive}{i} excludes regular zeros of $a$ in $D$. At such a zero, $a_+$ is not differentiable. Since $\partial_\eta\Theta>0$, the same holds for $u_k$ by \eqref{eq:control-branches} and \eqref{eq:theta-partials}. We return to condition \partref{thm:c1-primitive}{ii} below under \eqref{eq:nondegenerate}. First we consider higher regularity when all partial derivatives of $w$ of orders $1,\ldots,q$ vanish on $S$.

\begin{proposition}\label{thm:cq}
In the setting of \resultref{Theorem~}{thm:continuity}, let $q\geq1$ be an integer, $a,b,r^{\pm}\in C^{q}(\Omega)$, $m>q$ and $k>0$. If $w\in C^{q}(\Omega)$ and all partial derivatives of $w$ of orders $1,\dots,q$ vanish on $S$, then $u_{k}\in C^{q}(\Omega)$ and its partial derivatives of orders $1,\dots,q$ vanish on $S$.
\end{proposition}

\begin{proof}[\proofref{thm:cq}]
As in \resultpartref{Lemma~}{thm:damping}{b}, the functions $z^{\pm}:=(\pm b)_{+}^{m}r^{\mp}$ belong to $C^{q}(\Omega)$ and their partial derivatives of orders $0,\dots,q$ vanish on $\{b=0\}$; on $D^{\pm}$ one has $z=z^{\pm}$, and $u_{k}\in C^{q}(D)$ by \eqref{eq:control-branches}. Fix $x_{0}\in S\cap\overline D$. As $x\to x_{0}$ within a branch, $(w/r^{\mp},z)\to(0,0)$, so the partial derivatives of $\Theta$ that occur in the chain rule remain bounded, and $\Theta\to0$. By the chain rule and the Leibniz rule, every partial derivative of $u_{k}$ of order between $1$ and $q$ is a finite sum of products, each of which contains at least one of the following factors: $\Theta$, $w$, a partial derivative of $w$ of positive order, or a partial derivative of $z$. All these factors tend to zero, by the hypothesis on $w$ and the properties of $z^{\pm}$, while the remaining factors stay bounded. Starting from the continuity of $u_{k}$, \resultref{Lemma~}{thm:gluing} gives $u_{k}\in C^{1}(\Omega)$ with $\nabla u_{k}=0$ on $S$; applying the lemma successively to the partial derivatives of orders $1,\dots,q-1$ completes the proof.
\end{proof}

\subsection*{Differentiability at the equilibrium}
We return to the setting \eqref{eq:nondegenerate} and determine the first-order behaviour of the feedback at the origin.

\begin{lemma}\label{thm:first-order}
Assume \eqref{eq:nondegenerate} and \eqref{eq:kernel-condition}, let $V$ be a CLF on a ball $B_{\varrho}(0)$ on which \resultref{Lemma~}{thm:kernel-lemma} applies, and let $k>0$, $m>1$. Then, as $y\to0$,
\begin{equation}\label{eq:first-order}
u_{k}(y)=-2w(y)+o(\abs{y}),\qquad w(y)=\frac{Q_{+}(y)}{\ell(y)}+o(\abs{y}),
\end{equation}
where the quotient is understood as $0$ when $Q(y)\leq0$.
\end{lemma}

\begin{proof}[\proofref{thm:first-order}]
Near the origin the bounds that are not identically zero lie between two positive constants. By \resultref{Lemma~}{thm:psi} and \eqref{eq:control-branches}, on each nonempty branch $D^{\pm}$,
\begin{equation*}
u_{k}=-2w\mp k\,r\,z+O\bigl(w^{2}+\abs{w}z+z^{2}\bigr),
\end{equation*}
and $\abs{w}\leq C_{\ast}\abs{y}$, $z=O(\abs{y}^{m})=o(\abs{y})$ by \resultref{Lemma~}{thm:kernel-lemma}; on $S$ both $u_{k}$ and $w$ vanish. This proves the first relation. For the second, both terms vanish where $a\leq0$ and $Q\leq0$. On $\{a>0\}\cup\{Q>0\}$, \resultpartref{Lemma~}{thm:kernel-lemma}{a} and $b-\ell=o(\abs{y})$ show that $\abs{b}$ and $\abs{\ell}$ are bounded below by $\abs{y}/(2C_{\ast})$ for small $y$, and
\begin{equation*}
\Bigl|\frac{a_{+}}{b}-\frac{Q_{+}}{\ell}\Bigr|\leq\frac{\abs{a-Q}}{\abs{b}}+Q_{+}\frac{\abs{\ell-b}}{\abs{b}\abs{\ell}}
=\frac{o(\abs{y}^{2})}{\abs{y}}+\frac{O(\abs{y}^{2})\,o(\abs{y})}{\abs{y}^{2}}=o(\abs{y}).\qedhere
\end{equation*}
\end{proof}

\pagebreak[3]
\begin{theorem}\label{thm:equilibrium}
Assume \eqref{eq:nondegenerate}, and let $k>0$, $m>1$.
\begin{enumerate}
\item[\partmark{thm:equilibrium}{a}] If the bounds are one-sided and $V$ is a CLF on a neighbourhood of the origin, then $Q\leq0$ on $\R^{n}$, that is, $A^{T}P+PA\preceq0$, and $A$ has no eigenvalue with positive real part.
\item[\partmark{thm:equilibrium}{b}] Assume condition \eqref{eq:kernel-condition} and let $V$ be a CLF on a neighbourhood of the origin; for two-sided bounds this is automatic by \resultref{Proposition~}{thm:local-clf}. Then $u_{k}$ is locally Lipschitz near the origin and
\begin{equation}\label{eq:directional-derivative}
u_{k}(y)=L(y)+o(\abs{y}),\qquad
L(d):=
\begin{cases}
-\dfrac{2Q(d)}{\ell(d)}, & Q(d)>0,\\[6pt]
0, & Q(d)\leq0;
\end{cases}
\end{equation}
in particular $L(d)$ is the one-sided directional derivative of $u_{k}$ at the origin in the direction $d$.
\item[\partmark{thm:equilibrium}{c}] In the situation of \partref{thm:equilibrium}{b}, if $Q\leq0$ on $\R^{n}$, then $u_{k}$ is differentiable at the origin and $\nabla u_{k}(0)=0$. If $n\geq2$ and $Q$ takes a positive value, then $L$ is not linear and $u_{k}$ is not differentiable at the origin, for any admissible choice of the bounds, of $k>0$, and of $m>1$.
\end{enumerate}
\end{theorem}

\begin{proof}[\proofref{thm:equilibrium}]
We first note that $Q\leq0$ on $\R^{n}$ implies that no eigenvalue of $A$ has positive real part: if $Av=\lambda v$ with $v\in\mathbb{C}^{n}\setminus\{0\}$, then $v^{\ast}(A^{T}P+PA)v=2\operatorname{Re}(\lambda)\,v^{\ast}Pv\leq0$ and $v^{\ast}Pv>0$.

\partref{thm:equilibrium}{a} Suppose $Q(v)>0$ for some $v$. The set $\{Q>0\}$ is open and symmetric under $y\mapsto-y$, and $\ell$ is a nonzero linear form, so there is $d$ with $Q(d)>0$ and $\ell(d)\neq0$. Choose the sign of $d$ so that the bound selected by the sign of $\ell(d)$ in \eqref{eq:r-def} vanishes identically. By \eqref{eq:ab-expansions}, $b(td)=t\ell(d)+o(t)$ has the sign of $\ell(d)$ for small $t>0$, so $\mu(td)=0$, while $a(td)=t^{2}Q(d)+o(t^{2})>0$. Thus \eqref{eq:clf-condition} fails at points arbitrarily close to the origin.

\partref{thm:equilibrium}{b} Local Lipschitz continuity is \resultpartref{Proposition~}{thm:lipschitz}{c}, and \eqref{eq:directional-derivative} is \eqref{eq:first-order}. Since $L$ is positively homogeneous of degree one, $u_{k}(td)=tL(d)+o(t)$ as $t\to0^{+}$.

\partref{thm:equilibrium}{c} If $Q\leq0$, then $L\equiv0$ and $u_{k}(y)=o(\abs{y})$. Let $n\geq2$ and $Q(v)>0$. If $u_{k}$ were differentiable at the origin, $L$ would be a linear form. Now $L$ vanishes on the open cone $\{Q<0\}$, which is nonempty because it contains $\ker\ell\setminus\{0\}$; a linear form vanishing on a nonempty open set is zero. But $\ell(v)\neq0$ by \eqref{eq:kernel-condition}, so $L(v)=-2Q(v)/\ell(v)\neq0$, a contradiction.
\end{proof}

\begin{remark}\label{rem:equilibrium}
(i) The directional derivative $L$ in \eqref{eq:directional-derivative} depends only on $P$, $A$, and $g_{0}$. Thus, for $n\geq2$ and in the situation of \resultpartref{Theorem~}{thm:equilibrium}{b}, at an equilibrium at which $A^{T}P+PA\not\preceq0$, in particular at one whose linearization has an eigenvalue with positive real part, no member of the family \eqref{eq:control} is differentiable, regardless of the choice of $k>0$ and $m>1$. By \eqref{eq:decrease} and \eqref{eq:first-order}, along the closed loop $\dot V=-\abs{Q(y)}+o(\abs{y}^{2})$, so the homogeneous term of degree two is independent of the gain and vanishes on the cone $\{Q=0\}$.

(ii) The hypothesis $n\geq2$ cannot be omitted. For $\dot x=\alpha x+u$ with $\alpha>0$, $V=x^{2}/2$, and constant two-sided bounds, one has $w(x)=\alpha x$ near the origin, and $u_{k}$ is of class $C^{1}$ there with $u_{k}'(0)=-2\alpha$ by \resultref{Theorem~}{thm:c1}.

(iii) The same phenomenon occurs for other universal formulas. For the linear system $\dot y=Ay+g_{0}u$ and $V=\tfrac12y^{T}Py$, Sontag's formula \cite{sontag1989} reads $-\bigl(Q+\sqrt{Q^{2}+\ell^{4}}\bigr)/\ell$ where $\ell\neq0$; it is positively homogeneous of degree one and, in general, not linear.

\partmark{rem:equilibrium}{iv} Differentiability at the origin need not extend to any neighbourhood. Take $\dot x=x^3+u$, $\dot y=-y$, $U=[-1,1]$ and $V=(x^2+y^2)/2$ on the open unit disc. Here $a=x^4-y^2<\abs{x}=\mu$ off the origin and $b=x$. Since $Q=-y^2$ is strictly negative on $\ker\ell\setminus\{0\}$, where $\ell(x,y)=x$, \resultpartref{Theorem~}{thm:equilibrium}{c} gives $\nabla u_k(0)=0$ for $m>1$. Yet each $(t,t^2)$ with $t\ne0$ sufficiently small is a regular zero of $a$. There $b\ne0$ and $a_+$ is not differentiable. Since $\partial_\eta\Theta>0$, \eqref{eq:control-branches} and \eqref{eq:theta-partials} imply that $u_k$ is not differentiable there either.
\end{remark}

\section{Feedback design around a nominal control law}\label{sec:recentring}

Under the hypotheses of \resultpartref{Theorem~}{thm:equilibrium}{b}, including $m>1$ and condition \eqref{eq:kernel-condition}, the first-order term of \eqref{eq:control} is $-2Q_{+}/\ell$, extended by zero where $Q\leq0$. In dimension at least two, this homogeneous function is nonlinear whenever $A^{T}P+PA\not\preceq0$. We now write $u=u_0(x)+v$ and design the correction $v$ around a nominal feedback $u_0$. This replaces the Lie derivative $a=L_fV$ by $L_{f+gu_0}V=a+bu_0$, the derivative of $V$ under the nominal feedback.

For this construction the bounds \eqref{eq:bounds} are two-sided. A \defi{nominal feedback} is a function $u_{0}\in C^{1}(\Omega)$ such that
\begin{equation}\label{eq:nominal}
-r^{-}(x)<u_{0}(x)<r^{+}(x)\quad(x\in\Omega),\qquad u_{0}(0)=0 .
\end{equation}
The change of input $v=u-u_0(x)$ gives the transformed system
\begin{equation}\label{eq:residual-system}
\dot x=\widetilde f(x)+g(x)v,\qquad \widetilde f:=f+g\,u_{0},\qquad v\in\widetilde U(x):=[-\rho^{-}(x),\rho^{+}(x)],
\end{equation}
where $\rho^{-}:=r^{-}+u_{0}$ and $\rho^{+}:=r^{+}-u_{0}$. Then $\widetilde f\in C^{1}$, $\widetilde f(0)=0$, the pair $(\rho^{-},\rho^{+})$ is a two-sided pair of bounds in the sense of \eqref{eq:bounds}, and $u\in U(x)$ if and only if $u-u_{0}(x)\in\widetilde U(x)$. For the transformed system we use the notation
\begin{equation}\label{eq:residual-data}
\widetilde a:=L_{\widetilde f}V=a+b\,u_{0},\qquad
\rho:=\begin{cases}\rho^{-},&b\geq0,\\ \rho^{+},&b<0,\end{cases}\qquad
\widetilde\mu:=\abs{b}\rho,\qquad
\widetilde w:=\begin{cases}\widetilde a_{+}/b,&b\neq0,\\ 0,&b=0.\end{cases}
\end{equation}

\begin{lemma}\label{thm:recentring-identity}
For every nominal feedback, $\widetilde a-\widetilde\mu=a-\mu$ on $\Omega$. Consequently, $V$ is a CLF for \eqref{eq:affine} with respect to $(r^{-},r^{+})$ if and only if it is a CLF for \eqref{eq:residual-system} with respect to $(\rho^{-},\rho^{+})$, and the SCP holds for one problem if and only if it holds for the other. The hypotheses of \resultref{Theorem~}{thm:continuity} are equivalent for $(a,b,r^{\pm},Z)$ and $(\widetilde a,b,\rho^{\pm},Z)$. The same holds with $C^1$ regularity of the two Lie derivatives.
\end{lemma}

\begin{proof}[\proofref{thm:recentring-identity}]
If $b>0$, then $\widetilde a-\widetilde\mu=a+bu_{0}-b(r^{-}+u_{0})=a-br^{-}$; if $b<0$, then $\widetilde a-\widetilde\mu=a+bu_{0}+b(r^{+}-u_{0})=a+br^{+}$; if $b=0$ both sides equal $a$. The identity gives the same strict inequality off $Z$ for both systems and, by \resultref{Lemma~}{thm:saturated-min}, the equivalence of the CLF conditions. Since $\widetilde a=a+bu_0$ and $u_0$ is of class $C^1$, the pair $(a,b)$ is continuous if and only if $(\widetilde a,b)$ is continuous, and likewise for $C^1$ regularity. For the SCP, $\nabla V\cdot(f+gu)=\nabla V\cdot(\widetilde f+g(u-u_{0}))$, and $u_{0}(x)\to0$ as $x\to0$.
\end{proof}

\begin{definition}\label{def:recentred}
Let $V$ be a CLF with respect to two-sided bounds, let $u_{0}$ be a nominal feedback, and fix $k>0$ and $m\geq1$. Let $\widetilde u_{k}$ denote the feedback obtained by applying \eqref{eq:control} to the transformed system \eqref{eq:residual-system}. We call $u_{k}^{[u_{0}]}:=u_{0}+\widetilde u_{k}$ the \defi{feedback recentred at $u_{0}$}. Explicitly, $u_{k}^{[u_{0}]}=u_{0}$ on $\{b=0\}$ and, on $\{b\neq0\}$,
\begin{equation}\label{eq:recentred}
u_{k}^{[u_{0}]}=u_{0}-\rho\,\sgn(b)\Bigl[1-\widetilde\lambda\exp\Bigl(\frac{\log\widetilde\lambda}{\widetilde\lambda}-k\abs{b}^{m}\rho\Bigr)\Bigr],
\qquad
\widetilde\lambda:=1-\frac{(a+b\,u_{0})_{+}}{\abs{b}\,\rho}.
\end{equation}
\end{definition}

For $u_{0}\equiv0$, \eqref{eq:recentred} reduces to the original feedback family \eqref{eq:control}. By \resultref{Lemma~}{thm:recentring-identity}, all the results of Sections~\ref{sec:family}--\ref{sec:c1} apply to $\widetilde u_{k}$. We collect their consequences for $u_{k}^{[u_{0}]}$.

\begin{theorem}\label{thm:recentred}
Let $V$ be a CLF for \eqref{eq:affine} on $\Omega$ with respect to two-sided bounds, let $u_{0}$ be a nominal feedback, $k>0$, $m\geq1$, and $u:=u_{k}^{[u_{0}]}$.
\begin{enumerate}
\item[\partmark{thm:recentred}{a}] $u$ is admissible; more precisely, $-r^{-}<u<u_{0}$ on $\{b>0\}$, $u_{0}<u<r^{+}$ on $\{b<0\}$, and $u=u_{0}$ on $\{b=0\}$.
\item[\partmark{thm:recentred}{b}] $a+bu<0$ on $\Omega\setminus\{0\}$, and $a+bu=a-\mu+(\widetilde\mu-\widetilde a_{+})\exp\bigl(\log\widetilde\lambda/\widetilde\lambda-k\abs{b}^{m}\rho\bigr)$ on $\{b\neq0\}$.
\item[\partmark{thm:recentred}{c}] $u(x)\to u_{\mathrm{op}}(x)$ as $k\to\infty$, for every $x$ with $b(x)\neq0$.
\item[\partmark{thm:recentred}{d}] $u$ is continuous on $\Omega$ if and only if $V$ has the SCP. In that case the conclusions of \resultpartref{Theorem~}{thm:basic}{d} hold for the closed loop defined by $u$.
\item[\partmark{thm:recentred}{e}] Let $V\in C^{2}(\Omega)$. If $\widetilde w$ is locally Lipschitz on $\Omega$, so is $u$; this is the case if \eqref{eq:nondegenerate} and \eqref{eq:kernel-condition} hold. If $m>1$, then $u\in C^{1}(\Omega)$ if and only if $\widetilde w\in C^{1}(\Omega)$.
\end{enumerate}
\end{theorem}

\begin{proof}[\proofref{thm:recentred}]
By \resultref{Lemma~}{thm:recentring-identity}, $V$ is a CLF for the transformed system \eqref{eq:residual-system}. \resultpartref{Theorem~}{thm:basic}{a} gives $-\rho^{-}<\widetilde u_{k}<0$ on $\{b>0\}$ and $0<\widetilde u_{k}<\rho^{+}$ on $\{b<0\}$, which is \partref{thm:recentred}{a}. Since $a+bu=\widetilde a+b\,\widetilde u_{k}$, \partref{thm:recentred}{b} is \resultpartref{Theorem~}{thm:basic}{b} together with $\widetilde a-\widetilde\mu=a-\mu$. For \partref{thm:recentred}{c}, when $b\ne0$, $\widetilde u_{k}\to-\rho\,\sgn b$ and $u_{0}-\rho\,\sgn b=-r\,\sgn b$. Item \partref{thm:recentred}{d} follows from \resultref{Lemma~}{thm:recentring-identity} and \resultpartref{Theorem~}{thm:continuity}{c}, and item \partref{thm:recentred}{e} from \resultref{Proposition~}{thm:lipschitz} and \resultref{Theorem~}{thm:c1} applied to \eqref{eq:residual-system}, since $u_{0}\in C^{1}(\Omega)$. The transformed system satisfies \eqref{eq:nondegenerate} and \eqref{eq:kernel-condition} whenever the original system does, since $\nabla V\cdot\widetilde f$ and $\nabla V\cdot f$ have the same quadratic part on $\ker\ell$.
\end{proof}

Thus the recentred law is admissible and decreases $V$ strictly away from the origin even if $u_0$ does not stabilize the system. No compatibility between $u_0$ and $V$ is required. The quotient $\widetilde w$ in \eqref{eq:residual-data} governs regularity and vanishes wherever $a+bu_{0}\leq0$. At such points, \resultpartref{Lemma~}{thm:damping}{a} applied to \eqref{eq:residual-system} gives
\begin{equation}\label{eq:recentred-damping}
u_{k}^{[u_{0}]}=u_{0}+\widetilde\delta_{k},\qquad \widetilde\delta_{k}:=-\rho\,\sgn(b)\bigl[1-\exp\bigl(-k\abs{b}^{m}\rho\bigr)\bigr].
\end{equation}

\subsection*{The nominal feedback gain and local stability}
Assume \eqref{eq:nondegenerate}. For a nominal feedback $u_{0}$, let $k_{0}:=\nabla u_{0}(0)$, so that the local feedback gain is the row vector $k_0^T$. The linearization of $\widetilde f$ at the origin is $A+g_{0}k_{0}^{T}$, and the quadratic form associated with the nominal closed loop is
\begin{equation}\label{eq:Q-tilde}
\widetilde Q(y):=y^{T}P(A+g_{0}k_{0}^{T})y=Q(y)+\ell(y)\,(k_{0}\cdot y),
\end{equation}
which coincides with $Q$ on $\ker\ell$. Thus condition \eqref{eq:kernel-condition} holds for the transformed system if and only if it holds for the original one. For $k_0=-\kappa Pg_0$, we have $\widetilde Q=Q-\kappa\ell^2$. The existence of a scalar multiplier $\kappa$ for which $Q-\kappa\ell^2\prec0$ follows from the rank-one case of Finsler's lemma \cite[\S2.6]{boyd1994}. The next lemma determines the smallest nonnegative gain $\kappa$ for which $Q-\kappa\ell^2\preceq0$. When $Q$ takes a positive value, the matrix determinant lemma gives \eqref{eq:critical-slope}.

\begin{lemma}\label{thm:critical-slope}
Assume \eqref{eq:nondegenerate} and \eqref{eq:kernel-condition}, and let $M:=\tfrac12(PA+A^{T}P)$ and $c:=Pg_{0}$, so that $Q(y)-\kappa\,\ell(y)^{2}=y^{T}(M-\kappa\,cc^{T})y$.
\begin{enumerate}
\item[\partmark{thm:critical-slope}{a}] There is $\kappa\geq0$ with $Q-\kappa\ell^{2}\prec0$. The \defi{threshold gain} $\kappa_{\ast}:=\min\{\kappa\geq0:Q-\kappa\ell^{2}\preceq0\}$ is well defined; for $\kappa\geq0$, $Q-\kappa\ell^{2}\preceq0$ if and only if $\kappa\geq\kappa_{\ast}$; and $Q-\kappa\ell^{2}\prec0$ for every $\kappa>\kappa_{\ast}$.
\item[\partmark{thm:critical-slope}{b}] $\kappa_{\ast}=0$ if and only if $Q\leq0$ on $\R^{n}$. Otherwise $M$ is invertible, has exactly one positive eigenvalue, and
\begin{equation}\label{eq:critical-slope}
\kappa_{\ast}=\frac{1}{c^{T}M^{-1}c}.
\end{equation}
\end{enumerate}
\end{lemma}

\begin{proof}[\proofref{thm:critical-slope}]
\partref{thm:critical-slope}{a} If no such $\kappa$ exists, for every $j\in\mathbb{N}$ there is $y_{j}$ with $\abs{y_{j}}=1$ and $Q(y_{j})\geq j\,\ell(y_{j})^{2}$. A limit point $\bar y$ of $(y_{j})$ satisfies $\ell(\bar y)=0$ and $Q(\bar y)\geq0$, contradicting \eqref{eq:kernel-condition}. The set of $\kappa\geq0$ with $Q-\kappa\ell^{2}\preceq0$ is therefore nonempty; it is closed and, since $\ell^{2}\geq0$, it is an interval $[\kappa_{\ast},\infty)$. If $\kappa>\kappa_{\ast}$ and $Q(y)-\kappa\ell(y)^{2}=0$ with $y\neq0$, then $Q(y)-\kappa_{\ast}\ell(y)^{2}\leq0$ forces $\ell(y)=0$ and $Q(y)=0$, contradicting \eqref{eq:kernel-condition}.

\partref{thm:critical-slope}{b} The first assertion is clear. Let $Q$ take a positive value. Since $M$ is negative definite on the hyperplane $\ker\ell=c^{\perp}$, it has at least $n-1$ negative eigenvalues, and since $Q$ is not negative semidefinite it has a positive one; hence $M$ is invertible. For $\kappa\geq0$ the eigenvalues of $M-\kappa cc^{T}$ are nonincreasing functions of $\kappa$, so $n-1$ of them remain negative, and the largest one is positive for $\kappa=0$, nonpositive exactly for $\kappa\geq\kappa_{\ast}$ by \partref{thm:critical-slope}{a}, and therefore zero at $\kappa=\kappa_{\ast}$. Thus $\det(M-\kappa_{\ast}cc^{T})=\det(M)\,(1-\kappa_{\ast}\,c^{T}M^{-1}c)=0$, which gives \eqref{eq:critical-slope}.
\end{proof}

\begin{theorem}\label{thm:recentred-equilibrium}
Assume \eqref{eq:nondegenerate}, two-sided bounds, and condition \eqref{eq:kernel-condition}. Let $u_{0}$ be a nominal feedback, $k_{0}=\nabla u_{0}(0)$, $\widetilde Q$ as in \eqref{eq:Q-tilde}, $k>0$, $m>1$, and $u:=u_{k}^{[u_{0}]}$, considered on a ball $B_{\varrho}(0)$ on which $V$ is a CLF.
\begin{enumerate}
\item[\partmark{thm:recentred-equilibrium}{a}] $u$ is locally Lipschitz near the origin and
\begin{equation}\label{eq:recentred-first-order}
u(y)=k_{0}\cdot y+\widetilde L(y)+o(\abs{y}),\qquad
\widetilde L(d):=
\begin{cases}
-\dfrac{2\widetilde Q(d)}{\ell(d)}, & \widetilde Q(d)>0,\\[6pt]
0, & \widetilde Q(d)\leq0.
\end{cases}
\end{equation}
\item[\partmark{thm:recentred-equilibrium}{b}] If $\widetilde Q\leq0$ on $\R^{n}$, then $u$ is differentiable at the origin and $\nabla u(0)=k_{0}$. If $n\geq2$ and $\widetilde Q$ takes a positive value, then $u$ is not differentiable at the origin.
\item[\partmark{thm:recentred-equilibrium}{c}] If $\widetilde Q\prec0$, that is, if $P(A+g_{0}k_{0}^{T})+(A+g_{0}k_{0}^{T})^{T}P\prec0$, there is a neighbourhood $N$ of the origin on which $u=u_{0}+\widetilde\delta_{k}$, with $\widetilde\delta_{k}$ as in \eqref{eq:recentred-damping}. Consequently, $u\in C^{1}(N)$, $\nabla u(0)=k_{0}$, the closed-loop vector field $f+gu$ is of class $C^{1}$ on $N$, its Jacobian matrix at the origin is the Hurwitz matrix $A+g_{0}k_{0}^{T}$, and the origin is exponentially stable; if, in addition, $u_{0},b,r^{\pm}\in C^{q}(\Omega)$ and $m>q\geq1$, then $u\in C^{q}(N)$.
\end{enumerate}
\end{theorem}

\begin{proof}[\proofref{thm:recentred-equilibrium}]
The transformed system \eqref{eq:residual-system} satisfies \eqref{eq:nondegenerate} with $A+g_{0}k_{0}^{T}$ in place of $A$. It satisfies \eqref{eq:kernel-condition} because $\widetilde Q=Q$ on $\ker\ell$. By \resultref{Lemma~}{thm:recentring-identity}, $V$ is a CLF for the transformed system on $B_{\varrho}(0)$. \resultpartref{Theorem~}{thm:equilibrium}{b} therefore gives $\widetilde u_{k}(y)=\widetilde L(y)+o(\abs{y})$ and the local Lipschitz continuity of $\widetilde u_{k}$; adding $u_{0}(y)=k_{0}\cdot y+o(\abs{y})$ proves \partref{thm:recentred-equilibrium}{a}. Part \partref{thm:recentred-equilibrium}{b} follows from \resultpartref{Theorem~}{thm:equilibrium}{c} applied to $\widetilde u_{k}$, since $u$ is differentiable at the origin if and only if $\widetilde u_{k}$ is.

\partref{thm:recentred-equilibrium}{c} By \eqref{eq:ab-expansions} for the transformed system, $\widetilde a(y)=\widetilde Q(y)+o(\abs{y}^{2})$, so $\widetilde a<0$ on $N\setminus\{0\}$ for a suitable neighbourhood $N$ of the origin, and \eqref{eq:recentred-damping} holds on $N$. \resultpartref{Lemma~}{thm:damping}{b}, applied with the bounds $\rho^{\pm}$, with $q=1$ in general and with the given $q$ under the additional hypothesis, shows that $\widetilde\delta_{k}\in C^{q}(\Omega)$ with vanishing derivatives of orders $1,\dots,q$ on $\{b=0\}$; hence $u\in C^{q}(N)$ and $\nabla u(0)=\nabla u_{0}(0)$. The closed-loop vector field $F:=f+gu$ is then of class $C^{1}$ on $N$ with Jacobian $A+g_{0}k_{0}^{T}$ at the origin. Since $P\succ0$ and $P(A+g_{0}k_{0}^{T})+(A+g_{0}k_{0}^{T})^{T}P\prec0$, this matrix is Hurwitz by Lyapunov's theorem. Finally, $F(y)=(A+g_{0}k_{0}^{T})y+o(\abs{y})$, so the function $W(y):=y^{T}Py$ satisfies $\nabla W\cdot F=2\widetilde Q(y)+o(\abs{y}^{2})\leq-\epsilon\,W(y)$ near the origin for some $\epsilon>0$, which gives exponential stability.
\end{proof}

For comparison, consider pointwise minimum-norm control \cite{freeman1996,curtis2004}. With a nominal input, we seek a correction of minimum norm \cite[Example~1.1]{mestres2025}. Where $V$ is a CLF, set $\sigma=\mu-a$ and $W(x)=\sigma(x)\abs{x}^{2}/(1+\abs{x}^{2})$. At each $x$, minimize $\abs{u-u_0(x)}$ by projecting $u_{0}(x)$ onto the feasible interval $\{u\in U(x):a(x)+b(x)u\leq-W(x)\}$. This interval is nonempty since $0<W<\sigma$ off the origin and $a(0)=b(0)=W(0)=0$. The projection is
\[
u_{\mathrm p}(x)=
\begin{cases}
u_{0}(x)-\dfrac{(a(x)+b(x)u_{0}(x)+W(x))_{+}}{b(x)}, & b(x)\ne0,\\[6pt]
u_{0}(x), & b(x)=0 .
\end{cases}
\]
Indeed, if the nominal input violates the inequality, the boundary point $(-W-a)/b$ lies between $u_{0}$ and a minimizer of $a+bu$ on $U(x)$. Thus $u_{\mathrm p}$ is admissible and $\dot V\leq-W<0$ off the origin. Projecting onto the larger interval defined by $a+bu\leq0$ gives the correction $-\widetilde w$, which equals $-w$ when $u_{0}=0$. Under \eqref{eq:nondegenerate}, $\sigma(x)=O(\abs{x})$ as $x\to0$, so $W(x)=O(\abs{x}^{3})$. If $\widetilde Q\prec0$, then $a+bu_{0}=\widetilde Q+o(\abs{x}^{2})\leq-W$ near the origin, and $u_{\mathrm p}$ agrees there with $u_{0}$. In the same neighbourhood, the feedback \eqref{eq:recentred} adds the correction $\widetilde\delta_k$ in \eqref{eq:recentred-damping} to $u_0$. Where $b\ne0$, the recentred feedback converges to the minimizing control $u_{\mathrm{op}}$ as $k\to\infty$. \resultref{Theorem~}{thm:recentred-equilibrium} gives its first-order behaviour also in the semidefinite case.

A convenient class of nominal feedbacks is obtained from linear feedback by smooth saturation. For constant bounds $r^{-},r^{+}>0$ let
\begin{equation}\label{eq:logistic}
\varsigma(t):=\frac{r^{-}r^{+}\,(e^{\theta t}-1)}{r^{-}e^{\theta t}+r^{+}},\qquad \theta:=\frac{1}{r^{-}}+\frac{1}{r^{+}},
\end{equation}
which is an increasing real-analytic bijection of $\R$ onto $(-r^{-},r^{+})$ with $\varsigma(0)=0$ and $\varsigma'(0)=1$; for $r^{-}=r^{+}=r$ it is $r\tanh(t/r)$. For every $k_{0}\in\R^{n}$, $u_{0}(x):=\varsigma(k_{0}\cdot x)$ is a nominal feedback with $\nabla u_{0}(0)=k_{0}$.

\begin{corollary}\label{thm:damping-nominal}
Assume \eqref{eq:nondegenerate} with $V\in C^{q+1}(\Omega)$, $g\in C^{q}(\Omega)$, $q\geq1$, constant bounds $r^{-},r^{+}>0$, and condition \eqref{eq:kernel-condition}. Let $\kappa\geq0$, $u_{0}:=\varsigma(-\kappa\,L_{g}V)$ with $\varsigma$ as in \eqref{eq:logistic}, $k>0$, $m>q$, and $u:=u_{k}^{[u_{0}]}$. Then, near the origin,
\begin{equation}\label{eq:damping-nominal-first-order}
u(y)=-\kappa\,\ell(y)-\frac{2\bigl(Q(y)-\kappa\,\ell(y)^{2}\bigr)_{+}}{\ell(y)}+o(\abs{y}),
\end{equation}
where the quotient is understood as zero when its numerator vanishes. For $n\geq2$, $u$ is differentiable at the origin if and only if $\kappa\geq\kappa_{\ast}$, with $\kappa_{\ast}$ as in \resultref{Lemma~}{thm:critical-slope}. If $\kappa>\kappa_{\ast}$, then $u$ is of class $C^{q}$ near the origin, $\nabla u(0)=-\kappa Pg_{0}$, and the origin is exponentially stable for the closed loop, whose linearization is $A-\kappa\,g_{0}g_{0}^{T}P$.
\end{corollary}

\begin{proof}[\proofref{thm:damping-nominal}]
Here $b=L_{g}V\in C^{q}(\Omega)$, $\nabla b(0)=Pg_{0}$, $k_{0}=-\kappa Pg_{0}$, and $\widetilde Q=Q-\kappa\ell^{2}$. The assertions follow from \resultref{Theorem~}{thm:recentred-equilibrium} and \resultpartref{Lemma~}{thm:critical-slope}{a}.
\end{proof}

\begin{remark}\label{rem:stabilizability}
(i) A matrix $P\succ0$ satisfying \eqref{eq:kernel-condition} exists if and only if the pair $(A,g_{0})$ is stabilizable. Indeed, if $K$ is a row vector such that $A+g_{0}K$ is Hurwitz, Lyapunov's theorem provides $P\succ0$ with $P(A+g_{0}K)+(A+g_{0}K)^{T}P\prec0$, and then $Q(y)=y^{T}P(A+g_{0}K)y<0$ for $y\in\ker\ell\setminus\{0\}$; conversely, \resultpartref{Lemma~}{thm:critical-slope}{a} shows that $A-\kappa g_{0}g_{0}^{T}P$ is Hurwitz for $\kappa>\kappa_{\ast}$. For such a $P$, the gains $k_{0}^{T}$ covered by \resultpartref{Theorem~}{thm:recentred-equilibrium}{c} are precisely those for which $P$ is a strict Lyapunov matrix for $A+g_{0}k_{0}^{T}$. For example, if $P$ solves the algebraic Riccati equation for a linear-quadratic problem for $(A,g_{0})$ with positive definite state weight, the corresponding optimal gain satisfies this strict Lyapunov inequality.

(ii) Condition \eqref{eq:kernel-condition} implies that $\ker\ell$ contains no eigenvector of $A$ associated with a real nonnegative eigenvalue $\lambda$, because $Q(v)=\lambda\,v^{T}Pv\geq0$ for such an eigenvector $v$. In particular, when the linearization has a single eigenvalue with nonnegative real part, the corresponding eigendirection must be transverse to $\ker\ell$, the tangent hyperplane to $\{b=0\}$ at the origin.
\end{remark}

The next result gives a necessary condition on $Q$ for a feedback differentiable at the origin, with $u(0)=0$, to satisfy $\dot V\leq0$ near the origin.

\begin{proposition}\label{thm:necessity}
Let $V\in C^{2}(\Omega)$ satisfy $V(0)=0$ and $V>0$ on $\Omega\setminus\{0\}$, let $P:=\nabla^{2}V(0)$, $A:=Df(0)$, $g_0:=g(0)$, and let $Q$, $\ell$ be as in \eqref{eq:Q-ell-def}. Let $u\colon\Omega\to\R$ be differentiable at the origin with $u(0)=0$, and suppose that $a+bu\leq0$ on a neighbourhood of the origin.
\begin{enumerate}
\item[\partmark{thm:necessity}{a}] $Q(y)+\ell(y)\,(\nabla u(0)\cdot y)\leq0$ for all $y\in\R^{n}$; in particular $Q\leq0$ on $\ker\ell$.
\item[\partmark{thm:necessity}{b}] If, in addition, $u\geq0$ on $\Omega$ or $u\leq0$ on $\Omega$, as is the case for every admissible feedback under one-sided bounds, then $\nabla u(0)=0$ and $Q\leq0$ on $\R^{n}$. If moreover $u$ is of class $C^{1}$ near the origin, the linearization of the closed loop at the origin is $A$.
\end{enumerate}
\end{proposition}

\begin{proof}[\proofref{thm:necessity}]
\partref{thm:necessity}{a} As in \eqref{eq:ab-expansions}, $a(y)=Q(y)+o(\abs{y}^{2})$ and $b(y)=\ell(y)+o(\abs{y})$, while $u(y)=\nabla u(0)\cdot y+o(\abs{y})$. Hence $a+bu=Q(y)+\ell(y)(\nabla u(0)\cdot y)+o(\abs{y}^{2})\leq0$ near the origin, and the quadratic form on the right is nonpositive by homogeneity.

\partref{thm:necessity}{b} The origin is then an extremum of $u$, so $\nabla u(0)=0$, and \partref{thm:necessity}{a} gives $Q\leq0$. The Jacobian of $f+gu$ at the origin is $A+g_{0}\nabla u(0)^{T}=A$.
\end{proof}

Under \eqref{eq:nondegenerate}, an admissible feedback $u$ with $u(0)=0$, differentiable at the origin and satisfying $\dot V\le0$ nearby, requires $Q\le0$ on $\ker\ell$ by \resultref{Proposition~}{thm:necessity}. With two-sided bounds, strict negativity on $\ker\ell\setminus\{0\}$ allows one to choose a nominal gain for which \resultpartref{Theorem~}{thm:recentred-equilibrium}{c} gives local exponential stability. For one-sided bounds, a differentiable admissible feedback with $u(0)=0$ has zero gradient there and leaves the drift linearization unchanged, in agreement with the classical restrictions on positive controls for linear systems \cite{saperstone1971,brammer1972}. Sections~\ref{sec:example-scalar} and~\ref{sec:example-circle} illustrate how higher-order terms can nevertheless yield a continuously differentiable stabilizer.

\begin{remark}\label{rem:corners}
Let $V\in C^{2}(\Omega)$ be a CLF for two-sided bounds, let $u_0$ be a nominal feedback, and take $k>0$ and $m>1$. Away from the equilibrium, $u_{k}^{[u_{0}]}$ is locally Lipschitz and is of class $C^{1}$ near every point of $\{b=0\}$. At a point with $b\neq0$, it fails to be differentiable if and only if the point is a regular zero of $\widetilde a=a+bu_{0}$. This follows from \eqref{eq:control-branches} for the transformed system, as in the proof of \resultref{Corollary~}{thm:c1-primitive}. These zeros lie on the boundary of the region where the nominal feedback does not decrease $V$. Where $a+bu_0<0$, the correction is $\widetilde\delta_k$ in \eqref{eq:recentred-damping}. Its regularity follows from \resultref{Lemma~}{thm:damping} with bounds $\rho^\pm$.
\end{remark}

\newpage
\begin{remark}\label{rem:regularisation}
Let $V\in C^2(\Omega)$ be a CLF for the bounds \eqref{eq:bounds}, and fix $k>0$ and $m>1$. To restore differentiability at regular zeros of $a$ in $D$, we modify \eqref{eq:control} only where $\abs{a}<\mu\varepsilon$. We choose $\varepsilon:=\mu^2/(1+\mu^2)$ so that the half-width $\mu\varepsilon$ is asymptotic to $\mu^3$ as $\mu\to0$. On $D$, put $t=a/\mu$ and replace $h=t_+$ in \eqref{eq:lambda-z} by
\[
p_{\varepsilon}(t):=
\begin{cases}
(t+\varepsilon)^2/(4\varepsilon), & \abs{t}<\varepsilon,\\[2pt]
t_+, & \abs{t}\geq\varepsilon,
\end{cases}
\qquad
p_{\varepsilon}(t)-t_+=\frac{(\varepsilon-\abs{t})_+^2}{4\varepsilon}\leq\frac{\varepsilon}{4}.
\]
Leave the feedback unchanged on $S$. The two expressions for $p_{\varepsilon}$ agree to first order in $(t,\varepsilon)$ at $t=\pm\varepsilon$, and $t_+\leq p_{\varepsilon}(t)<1$ since $t<1$ and $0<\varepsilon<1$. Thus the modified law $\widehat u_k$ is of class $C^1$ on $D$. By \resultref{Lemma~}{thm:psi}, it is admissible and $b\widehat u_k=-\mu\Theta(p_{\varepsilon}(t),z)\leq-\mu\Theta(h,z)=bu_k$ on $D$. Hence $a+b\widehat u_k\leq a+bu_k<0$ off the origin. Near each point of $S\setminus\{0\}$, $a<-\mu\varepsilon$ by continuity, so both laws agree with \eqref{eq:damping}. By \resultpartref{Lemma~}{thm:damping}{b}, $\widehat u_k\in C^1(\Omega\setminus\{0\})$.

Under \eqref{eq:nondegenerate}, $\varepsilon=O(\abs{y}^2)$. Where the laws differ, $h$ and $p_{\varepsilon}(t)$ lie in $[0,\varepsilon]$, so \eqref{eq:theta-partials} gives $\widehat u_k-u_k=O(\abs{y}^2)$ as $y\to0$ for fixed $k$.

For two-sided bounds and a nominal feedback $u_0$, apply the same construction to \eqref{eq:recentred} with $\widetilde a$, $\widetilde\mu$ and $\widetilde\varepsilon:=\widetilde\mu^2/(1+\widetilde\mu^2)$ in place of $a$, $\mu$ and $\varepsilon$. Under \eqref{eq:nondegenerate}, if $\widetilde Q\prec0$, then $\widetilde a(y)\leq-c\abs{y}^2$ near zero for some $c>0$, whereas $\widetilde\mu\widetilde\varepsilon=O(\abs{y}^3)$. Thus the modified feedback coincides with \eqref{eq:recentred} near zero. It is therefore of class $C^1$ on the CLF domain $\Omega$ and retains the prescribed gain and local exponential stability of \resultpartref{Theorem~}{thm:recentred-equilibrium}{c}.
\end{remark}

\section{Examples}\label{sec:examples}

In the first two examples the input is nonnegative and the feedback \eqref{eq:control} is of class $C^1$ for $m>1$. In the last two the bounds are two-sided and the equilibrium has an unstable linearization. We use $m=2$ for the simulations. For \eqref{eq:control}, the one-sided directional derivative at the equilibrium depends nonlinearly on the direction. We choose the nominal feedback gains so that \eqref{eq:recentred} is of class $C^1$ near the equilibrium. We refer to \eqref{eq:control} as the basic law in these comparisons. We integrated the systems with DOP853, using relative tolerance $10^{-11}$, absolute tolerance $10^{-13}$ and maximum step $0.02$. For the pendulum and the HPA model we estimate the exponential decay rate of $\sqrt{V(y(t))}$ over $[t_1,t_2]$ from the two endpoint values using $\widehat\gamma=\log(V(y(t_1))/V(y(t_2)))/(2(t_2-t_1))$.

\subsection{A scalar system with nonnegative input}\label{sec:example-scalar}

Let $\varphi\in C^{1}(\R)$ satisfy $\varphi(0)=0$ and $\varphi(x)>0$ for $x\neq0$, and consider
\begin{equation}\label{eq:scalar-system}
\dot{x}=\frac{\varphi(x)}{1+\varphi(x)}-u,\qquad u\in U=[0,1].
\end{equation}
For $\varphi(x)=x^{2}$ this is the system considered in \cite{lin1995} with the open control value set $(0,1)$. The origin is an unstable equilibrium of the drift, and $\varphi'(0)=0$ because $\varphi$ has a minimum there. With $V(x)=\tfrac12x^{2}$,
\begin{equation*}
a(x)=\frac{x\varphi(x)}{1+\varphi(x)},\qquad b(x)=-x,\qquad r^{-}=0,\quad r^{+}=1,
\end{equation*}
so that $D=\{x>0\}$, $\mu(x)=x$ on $D$, $a<0$ on $\{x<0\}$, and $a-\mu=-x/(1+\varphi)<0$ on $D$. Hence $V$ is a proper CLF on $\R$, and $u_{\mathrm{op}}$ equals $1$ for $x>0$ and $0$ for $x\leq0$. For $x>0$ one has $h=\varphi/(1+\varphi)$, $\lambda=1/(1+\varphi)$, and \eqref{eq:control} becomes
\begin{equation}\label{eq:scalar-feedback}
u_{k}(x)=
\begin{cases}
1-\dfrac{\exp(-kx^{m})}{\bigl(1+\varphi(x)\bigr)^{2+\varphi(x)}}, & x>0,\\[8pt]
0, & x\leq0.
\end{cases}
\end{equation}

\begin{proposition}\label{thm:scalar}
For every $k>0$ and $m>1$, the feedback \eqref{eq:scalar-feedback} is of class $C^{1}$ on $\R$ with $u_{k}'(0)=0$, takes values in $[0,1)$, and renders the origin globally asymptotically stable for \eqref{eq:scalar-system}; the closed-loop system has unique solutions, and $u_{k}\to u_{\mathrm{op}}$ pointwise as $k\to\infty$. If $\varphi\in C^{q}(\R)$, $\varphi^{(j)}(0)=0$ for $1\leq j\leq q$, and $m>q$, then $u_{k}\in C^{q}(\R)$.
\end{proposition}

\begin{proof}[\proofref{thm:scalar}]
Here $w(x)=-\varphi(x)/(1+\varphi(x))$ for $x>0$ and $w(x)=0$ for $x\leq0$. Since $\varphi(0)=\varphi'(0)=0$, $w$ is of class $C^{1}$ on $\R$ with $w'(0)=0$, and under the additional hypothesis it is of class $C^{q}$ with $w^{(j)}=0$ on $S=\{x\leq0\}$ for $1\leq j\leq q$. The regularity statements follow from \resultref{Theorem~}{thm:c1} and \resultref{Proposition~}{thm:cq}; solutions are unique because the closed-loop vector field is then of class $C^{1}$; the remaining statements follow from \resultref{Theorem~}{thm:basic}.
\end{proof}

\begin{figure}[htbp]
\centering
\includegraphics[width=0.92\textwidth]{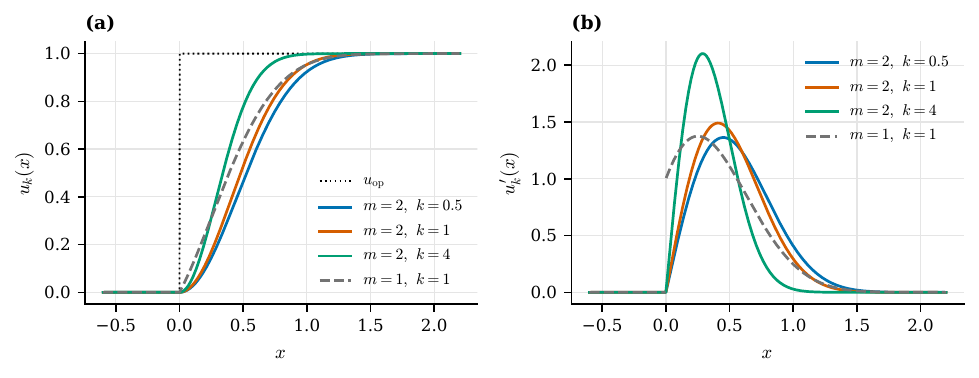}
\caption{The feedback \eqref{eq:scalar-feedback} for $\varphi(x)=x^{2}$. (a) $u_{k}$ for $m=2$ and three gains, the law with $m=1$, and the minimizing control $u_{\mathrm{op}}$. (b) Derivatives. For $m=1$, the left and right derivatives at the origin are $0$ and $k$, respectively.}
\label{fig:scalar}
\end{figure}

For $\varphi(x)=x^{2}$, $k=1$, and $m=2$ one finds $u_{k}(x)=3x^{2}-\tfrac92x^{4}+O(x^{6})$ as $x\to0^{+}$. Figure~\ref{fig:scalar} shows the feedback for several gains together with the law with $m=1$, whose one-sided derivatives at the origin are $0$ from the left and $k$ from the right.

\subsection{Stabilization of a circle with nonnegative input}\label{sec:example-circle}

Let $r_{0}>0$, $\rho:=\abs{x}$ for $x\in\R^{2}$, $s:=\rho-r_{0}$, $\gamma(s):=s^{2}/(1+s^{2})$, and consider
\begin{equation}\label{eq:circle-system}
\dot{x}=\begin{pmatrix}\gamma(s)&-1\\ 1&\gamma(s)\end{pmatrix}x-x\,u,\qquad u\in U=[0,1].
\end{equation}
In polar coordinates $\dot\rho=\rho\,(\gamma(s)-u)$, $\dot\theta=1$. For $u=0$ the circle $\mathcal C:=\{\rho=r_{0}\}$ is invariant. Solutions with $0<\rho(0)<r_0$ approach the circle, and those with $\rho(0)>r_0$ move away from it. The origin is an equilibrium for every feedback, so attraction to $\mathcal C$ can only hold on $\Omega:=\R^{2}\setminus\{0\}$. Take $V:=\tfrac12s^{2}$, which is smooth on $\Omega$ and vanishes exactly on $\mathcal C$. Then
\begin{equation*}
a=\frac{\rho\,s^{3}}{1+s^{2}},\qquad b=-\rho\,s,\qquad r^{-}=0,\quad r^{+}=1,
\end{equation*}
so that $D=\{s>0\}$, $\mu=\rho s$ and $a-\mu=-\rho s/(1+s^{2})<0$ on $D$, and $a<0$ on $\{s<0\}$. Thus $a<\mu$ on $\Omega\setminus\mathcal C$ and $b=0$ on $\mathcal C$, as required in \resultref{Theorem~}{thm:continuity} with $Z=\mathcal C$. Here $w=-s_{+}^{2}/(1+s^{2})$, $h=\gamma(s)$ on $D$, and \eqref{eq:control} becomes $u_{k}(x)=\upsilon_{k}(s(x))$ with
\begin{equation}\label{eq:circle-feedback}
\upsilon_{k}(s):=
\begin{cases}
1-\dfrac{\exp\bigl(-k\,(s(s+r_{0}))^{m}\bigr)}{(1+s^{2})^{2+s^{2}}}, & s>0,\\[8pt]
0, & s\leq0.
\end{cases}
\end{equation}

\begin{proposition}\label{thm:circle}
For every $k>0$ and $m>1$, the feedback $u_{k}=\upsilon_{k}\circ s$ is of class $C^{1}$ on $\R^{2}$ and takes values in $[0,1)$, and the closed-loop system has unique solutions. The circle $\mathcal C$ is invariant, and for every solution with $x(0)\neq0$ the function $\abs{s(t)}$ is nonincreasing and tends to zero. Thus $\mathcal C$ is asymptotically stable with region of attraction $\R^{2}\setminus\{0\}$.
\end{proposition}

\begin{proof}[\proofref{thm:circle}]
Since $s\mapsto s_{+}^{2}$ is of class $C^{1}$ and $s$ is smooth on $\Omega$, $w\in C^{1}(\Omega)$, and $u_{k}\in C^{1}(\Omega)$ by \resultref{Theorem~}{thm:c1}; as $u_{k}=0$ on the disc $\{\rho<r_{0}\}$, $u_{k}\in C^{1}(\R^{2})$. The range follows directly from \eqref{eq:circle-feedback}. The drift of \eqref{eq:circle-system} is of class $C^{1}$ on $\R^{2}$: the partial derivative of $x\mapsto\gamma(\abs{x}-r_{0})\,x_{i}$ with respect to $x_{j}$ is $\gamma'\,x_{i}x_{j}/\rho$, plus $\gamma$ if $i=j$, and it extends continuously to the origin because $\abs{x_{i}x_{j}}/\rho\leq\rho$. Hence the closed-loop vector field is of class $C^{1}$. The function $s$ obeys the scalar equation $\dot s=(s+r_{0})(\gamma(s)-\upsilon_{k}(s))$ on $s>-r_{0}$, whose right-hand side is positive for $-r_{0}<s<0$, zero at $s=0$, and negative for $s>0$, because $1-\upsilon_{k}(s)<(1+s^{2})^{-1}=1-\gamma(s)$ there. Hence $s(t)$ does not change sign and $\abs{s(t)}$ is nonincreasing; in particular, a solution with $x(0)\neq0$ remains in a compact annulus contained in $\Omega$ and is defined for all $t\geq0$, and $s(t)$ converges to $0$, the only zero of the right-hand side on $s>-r_{0}$.
\end{proof}

\subsection{The inverted pendulum}\label{sec:example-pendulum}

Consider the pendulum $\dot x_{1}=x_{2}$, $\dot x_{2}=-\sin x_{1}+u$, where $x_{1}$ is the angle measured from the downward position, with $u\in U=[-r^{-},r^{+}]$, $r^{-},r^{+}>0$. In the coordinates $y=x-(\pi,0)^{T}$ centred at the upright equilibrium,
\begin{equation}\label{eq:pendulum-system}
\dot{y}_{1}=y_{2},\qquad \dot{y}_{2}=\sin y_{1}+u,
\end{equation}
which is of the form \eqref{eq:affine} with $g=g_{0}=(0,1)^{T}$ and $A=\bigl(\begin{smallmatrix}0&1\\1&0\end{smallmatrix}\bigr)$, whose eigenvalues are $\pm1$. Let
\begin{equation}\label{eq:pendulum-V}
P=\begin{pmatrix}2&1\\1&1\end{pmatrix},\qquad V(y)=\tfrac12y^{T}Py=\tfrac12\bigl(y_{1}^{2}+(y_{1}+y_{2})^{2}\bigr).
\end{equation}
Then
\begin{equation}\label{eq:pendulum-ab}
b(y)=\ell(y)=y_{1}+y_{2},\qquad Q(y)=y_{1}^{2}+3y_{1}y_{2}+y_{2}^{2},\qquad a(y)=Q(y)+(\sin y_{1}-y_{1})\,b(y).
\end{equation}
On $\ker\ell=\{y_{2}=-y_{1}\}$ one has $a=Q=-y_{1}^{2}$, so \eqref{eq:kernel-condition} holds, while $Q(1,1)=5>0$.

\subsubsection*{A forward-invariant sublevel set}
Let $y$ satisfy $\ell(y)\neq0$ and put $\tau:=y_{1}/(y_{1}+y_{2})$. From \eqref{eq:pendulum-V} and \eqref{eq:pendulum-ab}, $2V=\ell^{2}(1+\tau^{2})$ and $Q=\ell^{2}(1+\tau-\tau^{2})$, whence
\begin{equation}\label{eq:pendulum-Gamma}
\frac{Q(y)}{\abs{\ell(y)}}=\sqrt{2V(y)}\;\frac{1+\tau-\tau^{2}}{\sqrt{1+\tau^{2}}}\leq\Gamma\sqrt{2V(y)},\qquad
\Gamma:=\max_{\tau\in\R}\frac{1+\tau-\tau^{2}}{\sqrt{1+\tau^{2}}}.
\end{equation}
The function of $\tau$ in \eqref{eq:pendulum-Gamma} tends to $-\infty$ as $\abs{\tau}\to\infty$, and its derivative vanishes only at the real root $\tau_{0}\approx0.3222$ of $\tau^{3}+3\tau-1$; hence the maximum is attained at $\tau_{0}$, and $\Gamma\approx1.15968<1.16$. Since $\abs{\sin y_{1}-y_{1}}\leq\abs{y_{1}}^{3}/6$ and $y_{1}^{2}\leq2V$, \eqref{eq:pendulum-ab} and \eqref{eq:pendulum-Gamma} give, for $b(y)\neq0$,
\begin{equation}\label{eq:pendulum-ratio}
\frac{a(y)}{\abs{b(y)}}\leq\Gamma\sqrt{2V(y)}+\frac{(2V(y))^{3/2}}{6}.
\end{equation}
On $\Omega_{1}:=\{V<0.085\}$ the right-hand side is smaller than $1.16\sqrt{0.17}+0.17^{3/2}/6<0.48997$. Consequently, if
\begin{equation}\label{eq:pendulum-bounds}
r^{-}\geq\tfrac12\quad\text{and}\quad r^{+}\geq\tfrac12,
\end{equation}
then $a-\mu<0$ on $\Omega_{1}\setminus\{0\}$: for $b\neq0$ by \eqref{eq:pendulum-ratio}, and for $b=0$ because $a=-y_{1}^{2}$ there. Thus $V$ is a CLF on $\Omega_{1}$ with respect to every pair of bounds satisfying \eqref{eq:pendulum-bounds}, and it has the SCP by \resultpartref{Lemma~}{thm:kernel-lemma}{c} and \resultref{Theorem~}{thm:continuity}. By \resultref{Lemma~}{thm:lyapunov}, the compact set
\begin{equation}\label{eq:pendulum-K}
K:=\{V\leq0.08\}=\{y:\ y_{1}^{2}+(y_{1}+y_{2})^{2}\leq0.16\}
\end{equation}
is forward invariant and contained in the region of attraction of the origin for every continuous admissible feedback that makes $a+bu<0$ on $\Omega_{1}\setminus\{0\}$, in particular for the feedbacks \eqref{eq:control} and \eqref{eq:recentred}; such a feedback satisfies $u(0)=0$, as \resultref{Lemma~}{thm:lyapunov} requires, because $a+bu=y_{2}(y_{2}+u)$ on $\{y_{1}=0\}$. On the nodes in $K$ of a uniform $1601\times1601$ grid of $[-0.45,0.45]\times[-0.9,0.9]$, the largest sampled value of $a_{+}/\abs{b}$ for $b\ne0$ was $0.4635$.

\subsubsection*{The basic family}
We fix
\begin{equation}\label{eq:pendulum-parameters}
r^{-}=\tfrac12,\qquad r^{+}=1,\qquad k=1,\qquad m=2 .
\end{equation}
By \resultpartref{Proposition~}{thm:lipschitz}{c} and \resultref{Theorem~}{thm:equilibrium}, the feedback \eqref{eq:control} is locally Lipschitz on $\Omega_{1}$ and is not differentiable at the origin; its directional derivatives \eqref{eq:directional-derivative} are, for instance,
\begin{equation*}
L(1,0)=-2,\qquad L(0,1)=-2,\qquad L(1,1)=-5 .
\end{equation*}
On the unit circle, $L(\cos\theta,\sin\theta)$ vanishes on the two arcs where $Q\leq0$. Figure~\ref{fig:pendulum}(b) shows the difference quotients at finite step $\varepsilon=10^{-4}$ for both families.

\subsubsection*{The recentred family}
\begin{figure}[htbp]
\centering
\includegraphics[width=0.95\textwidth]{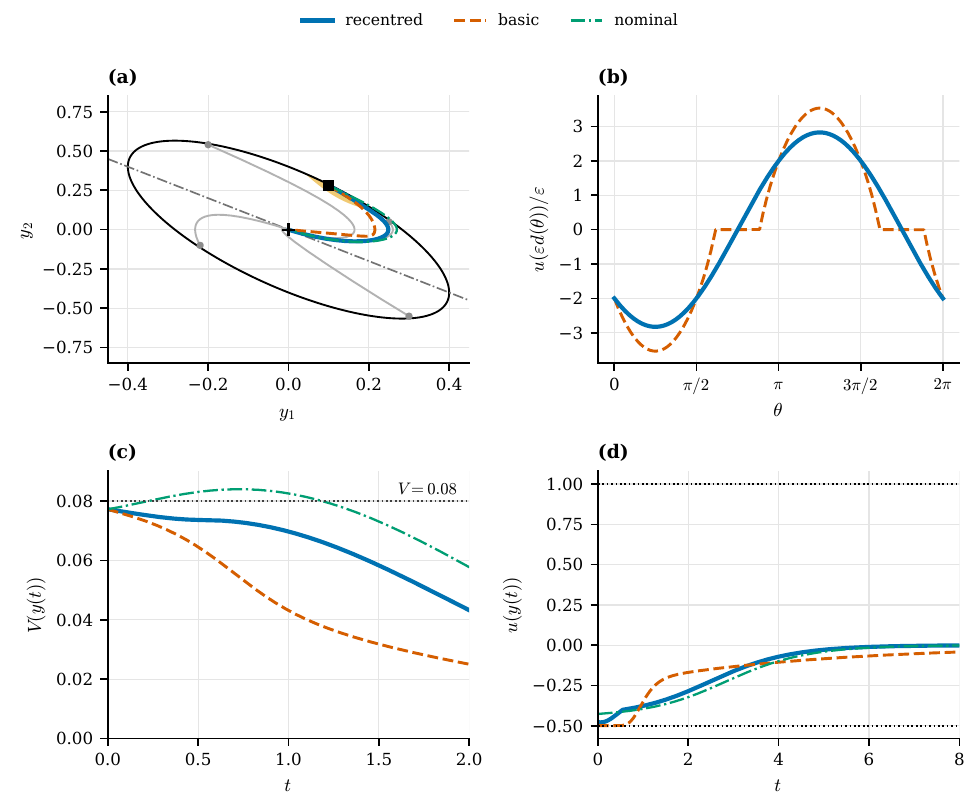}
\caption{Pendulum with parameters \eqref{eq:pendulum-parameters}. (a) Trajectories from $(0.10,0.28)$ (square) under all three laws and from four other states under the recentred law (grey). The ellipse bounds $K$, the dash-dotted line marks $b=0$, and shading marks $a+bu_0>0$ in $K$. (b) Difference quotients $u(\varepsilon d)/\varepsilon$ for the basic and recentred laws, with $d=(\cos\theta,\sin\theta)$ and $\varepsilon=10^{-4}$. (c) $V$ and (d) input for the initial state marked by the square. Dotted lines indicate $V=0.08$ and the input bounds, respectively.}
\label{fig:pendulum}
\end{figure}

Here $M=\bigl(\begin{smallmatrix}1&3/2\\3/2&1\end{smallmatrix}\bigr)$ and $c=(1,1)^{T}$, the eigenvalues of $M-\kappa\,cc^{T}$ are $-\tfrac12$ and $\tfrac52-2\kappa$, and the threshold gain in \resultref{Lemma~}{thm:critical-slope} is $\kappa_{\ast}=\tfrac54$. We take $\kappa=2$ and the nominal feedback of \resultref{Corollary~}{thm:damping-nominal},
\begin{equation}\label{eq:pendulum-nominal}
u_{0}(y)=\varsigma\bigl(-2(y_{1}+y_{2})\bigr),\qquad \varsigma(t)=\frac{e^{3t}-1}{e^{3t}+2},
\end{equation}
which takes values in $(-\tfrac12,1)$. Then $Q(y)-2\ell(y)^{2}=-(y_{1}^{2}+y_{1}y_{2}+y_{2}^{2})\prec0$, and \resultref{Corollary~}{thm:damping-nominal} shows that the recentred feedback $u=u_{k}^{[u_{0}]}$ is of class $C^{1}$ near the origin with $\nabla u(0)=(-2,-2)^{T}$; the linearization of the closed loop is $\bigl(\begin{smallmatrix}0&1\\-1&-2\end{smallmatrix}\bigr)$, with the double eigenvalue $-1$, and the upright equilibrium is exponentially stable. By \resultref{Theorem~}{thm:recentred}, on $\Omega_{1}$ the feedback $u$ takes values in $(-\tfrac12,1)$ and is locally Lipschitz, and $\dot V<0$ on $\Omega_{1}\setminus\{0\}$; hence every solution starting in $K$ converges to the equilibrium. Under the nominal feedback, $\dot V=a+bu_0$ was positive at $1.34\%$ of the sampled nonzero states in $K$ and attained a sampled maximum of $0.0140$. The shading in Figure~\ref{fig:pendulum}(a) marks the region where the nominal law increases $V$. Where $a+bu_0\le0$, the correction is $\widetilde\delta_k$ in \eqref{eq:recentred-damping}. By \resultref{Remark~}{rem:corners}, the recentred feedback fails to be differentiable at every regular zero of $a+bu_0$ with $b\ne0$.

We compared the basic law \eqref{eq:control}, the recentred law \eqref{eq:recentred} and the nominal law \eqref{eq:pendulum-nominal} alone over $0\le t\le20$. The five initial states were $(0.25,0.05)$, $(-0.20,0.54)$, $(0.30,-0.55)$, $(-0.22,-0.10)$ and $(0.10,0.28)$. At every sampled state along the first four trajectories under the recentred feedback, $a+bu_0\le0$. The fifth state lies in the shaded region and has $V=0.0772$. There $\dot V\approx+0.0100694$ under the nominal law and $\dot V\approx-0.0090556$ under the recentred law. The trajectory under the nominal law crossed $V=0.08$, reached a sampled maximum of $0.08395$ near $t=0.73$, and returned to $K$. The trajectory under the recentred law remained in $K$. At $t=20$ their state norms were $1.62\times10^{-7}$ and $1.12\times10^{-7}$, respectively. Table~\ref{tab:feedback-comparison} summarizes all five initial states.

\begin{remark}\label{rem:pendulum-general}
For a general matrix $P=\bigl(\begin{smallmatrix}p_{1}&p_{2}\\p_{2}&p_{3}\end{smallmatrix}\bigr)\succ0$ one has $\ell(y)=p_{2}y_{1}+p_{3}y_{2}$, and $Q=-p_{2}(p_{1}p_{3}-p_{2}^{2})\,y_{1}^{2}/p_{3}^{2}$ on $\ker\ell$. Hence \eqref{eq:kernel-condition} holds if and only if $p_{2}>0$; then $Q(1,0)=p_{2}>0$, and \eqref{eq:critical-slope} gives
\begin{equation*}
\kappa_{\ast}=\frac{(p_{1}+p_{3})^{2}-4p_{2}^{2}}{4p_{2}\,(p_{1}p_{3}-p_{2}^{2})}.
\end{equation*}
\end{remark}

\FloatBarrier
\subsection{A model of the hypothalamic--pituitary--adrenal axis}\label{sec:example-hpa}

Let
\begin{equation*}
H(s):=1+\frac{4s^{5}}{1+s^{5}}-\frac{s^{5}}{s^{5}+0.464^{5}},
\qquad
G(s):=1-\frac{1}{2}\,\frac{s^{5}}{1+s^{5}},
\end{equation*}
and consider the HPA axis model of Andersen, Vinther and Ottesen \cite{andersen2013}, with the unforced dynamics and parameter values in \cite[eq.~(36)]{doban2018}. Steentjes, Lazar and Doban \cite{steentjes2021} study feedback stabilization of an HPA equilibrium. Here we introduce a scalar control in the third equation and obtain
\begin{equation}\label{eq:hpa-system}
\dot{x}_{1}=H(x_{3})-4.79\,x_{1},\qquad
\dot{x}_{2}=G(x_{3})\,x_{1}-0.964\,x_{2},\qquad
\dot{x}_{3}=x_{2}-0.251\,x_{3}+u,
\end{equation}
with $u\in U=[-r,r]$. The vector field is smooth on $\{x_{3}>-0.464\}$, which contains the closed nonnegative octant.

\subsubsection*{Equilibria and linearization}
For $u=0$ the equilibria with $x_{3}>0$ are given by $x_{1}=H(x_{3})/4.79$, $x_{2}=0.251\,x_{3}$, and the positive roots $x_{3}$ of $G(x_{3})H(x_{3})/4.79=0.964\cdot0.251\,x_{3}$. After clearing the positive denominators, this is a polynomial equation of degree $16$ with rational coefficients, and Sturm's theorem shows that it has exactly three positive roots. They give
\begin{equation}\label{eq:hpa-equilibria}
\begin{aligned}
E_{1}&\approx(0.117035232931,\ 0.119930779818,\ 0.477811871786)^{T},\\
E_{2}&\approx(0.222481330810,\ 0.201782706527,\ 0.803915165445)^{T},\\
E_{3}&\approx(0.783290857102,\ 0.431608833983,\ 1.719557107503)^{T}.
\end{aligned}
\end{equation}
The target is $E_{2}=(\xi_{1},\xi_{2},\xi_{3})^{T}$, defined as the exact equilibrium. The Jacobian matrix of the open-loop vector field at $E_{2}$ and its spectrum are
\begin{equation}\label{eq:hpa-jacobian}
J\approx
\begin{pmatrix}
-4.79 & 0 & 4.32983060\\
0.87431394 & -0.964 & -0.13019864\\
0 & 1 & -0.251
\end{pmatrix},
\qquad
\spec(J)\approx\{0.25679,\,-1.71579,\,-4.54600\},
\end{equation}
so $E_{2}$ is a hyperbolic saddle with a one-dimensional unstable manifold; a unit eigenvector for the positive eigenvalue is $v_{u}\approx(0.60758,0.35961,0.70819)^{T}$.

\subsubsection*{Lyapunov function}
With $y=x-E_{2}$ the system takes the form \eqref{eq:affine} with $g=g_{0}=e_{3}$ and $A=J$. We use
\begin{equation}\label{eq:hpa-P}
P=\diag\bigl(1,1,\tfrac14\bigr),\qquad V(y)=\tfrac12\bigl(y_{1}^{2}+y_{2}^{2}+\tfrac14y_{3}^{2}\bigr),\qquad b(y)=\ell(y)=\tfrac14y_{3}.
\end{equation}
Write $p:=(y_{1},y_{2})^{T}$ and $s:=y_{3}$. The equilibrium relations $H(\xi_{3})=4.79\,\xi_{1}$, $G(\xi_{3})\xi_{1}=0.964\,\xi_{2}$, and $\xi_{2}=0.251\,\xi_{3}$ give the identity
\begin{equation}\label{eq:hpa-completion}
a=-p^{T}R(s)\,p+c(s)^{T}p-0.06275\,s^{2},
\end{equation}
where
\begin{equation*}
R(s):=\begin{pmatrix}4.79&-\tfrac12G(\xi_{3}+s)\\-\tfrac12G(\xi_{3}+s)&0.964\end{pmatrix},\qquad
c(s):=\begin{pmatrix}
H(\xi_{3}+s)-H(\xi_{3})\\
\xi_{1}\bigl(G(\xi_{3}+s)-G(\xi_{3})\bigr)+s/4
\end{pmatrix}.
\end{equation*}
In particular, on $\ker\ell=\{s=0\}$ both $a$ and $Q$ equal $-p^{T}R(0)p$, and $R(0)$ is positive definite. Hence \eqref{eq:kernel-condition} holds. The symmetric part of $PJ$ has eigenvalues approximately $-5.6633$, $-0.9586$, and $0.8052$, so $Q$ takes positive values.

\subsubsection*{A forward-invariant sublevel set}
Let $\Omega_{1}:=\{V<0.0151\}$, on which $\abs{s}<\sqrt{0.1208}<0.3476$. Exact computations with Sturm sequences give $0.8039<\xi_{3}<0.8040$, $\xi_{1}<0.223$, and $\abs{H'(t)}<5.05$ for $t\in[\tfrac{9}{20},\tfrac{29}{25}]$, an interval that contains $\xi_{3}+s$ for all $y\in\Omega_{1}$. Moreover $\tfrac12<G\leq1$ and $G'\leq0$ on $[0,\infty)$, and $\abs{G'}$ attains its maximum, smaller than $0.650684$, where $t^{5}=\tfrac23$. By the mean value theorem, for $y\in\Omega_{1}$,
\begin{equation}\label{eq:hpa-c-bounds}
\abs{c_{1}(s)}\leq5.05\,\abs{s},\qquad \abs{c_{2}(s)}\leq0.25\,\abs{s},
\end{equation}
the second estimate because $0<\tfrac14-0.223\cdot0.650684\leq\tfrac14+\xi_{1}G'\leq\tfrac14$. For such $y$ the matrix $R(s)$ is positive definite, and the entries of $R(s)^{-1}$ are nonnegative and increase with $G(\xi_{3}+s)\in(\tfrac12,1]$; hence they are bounded by those of the inverse of $R_{1}:=\bigl(\begin{smallmatrix}4.79&-0.5\\-0.5&0.964\end{smallmatrix}\bigr)$, and $c^{T}R(s)^{-1}c$ does not exceed the value of the quadratic form of $R_{1}^{-1}$ at the vector of the bounds \eqref{eq:hpa-c-bounds}. Maximizing \eqref{eq:hpa-completion} over $p$ therefore gives
\begin{equation}\label{eq:hpa-analytic-bound}
\begin{gathered}
a\leq\tfrac14\,c(s)^{T}R(s)^{-1}c(s)-0.06275\,s^{2}\leq C\,s^{2},\\
C:=\tfrac14\begin{pmatrix}5.05&0.25\end{pmatrix}R_{1}^{-1}\begin{pmatrix}5.05\\0.25\end{pmatrix}-0.06275<1.43387 .
\end{gathered}
\end{equation}
Since $b=s/4$, for $y\in\Omega_{1}$ with $s\neq0$,
\begin{equation}\label{eq:hpa-ratio}
\frac{a_{+}}{\abs{b}}\leq4C\abs{s}<4\cdot1.43387\cdot\sqrt{0.1208}<1.9935<2 .
\end{equation}
Together with $a=-p^{T}R(0)p<0$ on $\{s=0\}\setminus\{0\}$, this shows that $V$ is a CLF on $\Omega_{1}$ with respect to $U=[-2,2]$, and it has the SCP by \resultpartref{Lemma~}{thm:kernel-lemma}{c}. We take
\begin{equation}\label{eq:hpa-parameters}
r=2,\qquad k=1,\qquad m=2 .
\end{equation}
The compact ellipsoid $K:=\{V\leq0.015\}$ is contained in $\Omega_{1}$, and its translate $E_{2}+K$ lies in the region $x_{1}\geq0.049$, $x_{2}\geq0.028$, $x_{3}\geq0.457$. By \resultpartref{Theorems~}{thm:basic}{d} and~\resultpartref{}{thm:recentred}{d}, $K$ is forward invariant in the shifted coordinates for the feedbacks \eqref{eq:control} and \eqref{eq:recentred}. In the original coordinates, $E_2+K$ is contained in the region of attraction of $E_2$. The bound \eqref{eq:hpa-ratio} is conservative: among the grid points in $K$ with $b\ne0$, the largest sampled value of $a_{+}/\abs{b}$ was approximately $1.21$.

\subsubsection*{The two families}
By \resultref{Theorem~}{thm:equilibrium}, the feedback \eqref{eq:control} is locally Lipschitz and not differentiable at the origin; here $L(d)=-8Q_{+}(d)/d_{3}$, understood as zero where $Q(d)\leq0$, and from $Q(1,0,1)\approx-0.5229$, $Q(0,1,1)\approx-0.9069$, $Q(1,1,2)\approx3.7686$ one obtains $L(1,0,1)=L(0,1,1)=0$ and $L(1,1,2)\approx-15.07$. The threshold gain given by \eqref{eq:critical-slope} is $\kappa_{\ast}=16/(M^{-1})_{33}\approx15.799$, where $M$ is the symmetric part of $PJ$. We take $\kappa=20$, that is, the nominal feedback
\begin{equation}\label{eq:hpa-nominal}
u_{0}(y)=\varsigma(-5y_{3})=-2\tanh\bigl(\tfrac52y_{3}\bigr).
\end{equation}
By \resultref{Corollary~}{thm:damping-nominal}, the recentred feedback $u=u_{k}^{[u_{0}]}$ is of class $C^{1}$ near the origin with $\nabla u(0)=(0,0,-5)^{T}$, and $E_{2}$ is exponentially stable for the closed loop, whose linearization $J-5\,e_{3}e_{3}^{T}$ has the eigenvalues $-0.7818$ and $-5.1116\pm0.9171\,i$. On the nodes in $K$ of a uniform $141\times141\times281$ grid of $[-0.18,0.18]^2\times[-0.36,0.36]$, the derivative $\dot V=a+bu_0$ under the nominal feedback was positive at $0.77\%$ of the sampled nonzero states.

\begin{figure}[htbp]
\centering
\includegraphics[width=0.95\textwidth]{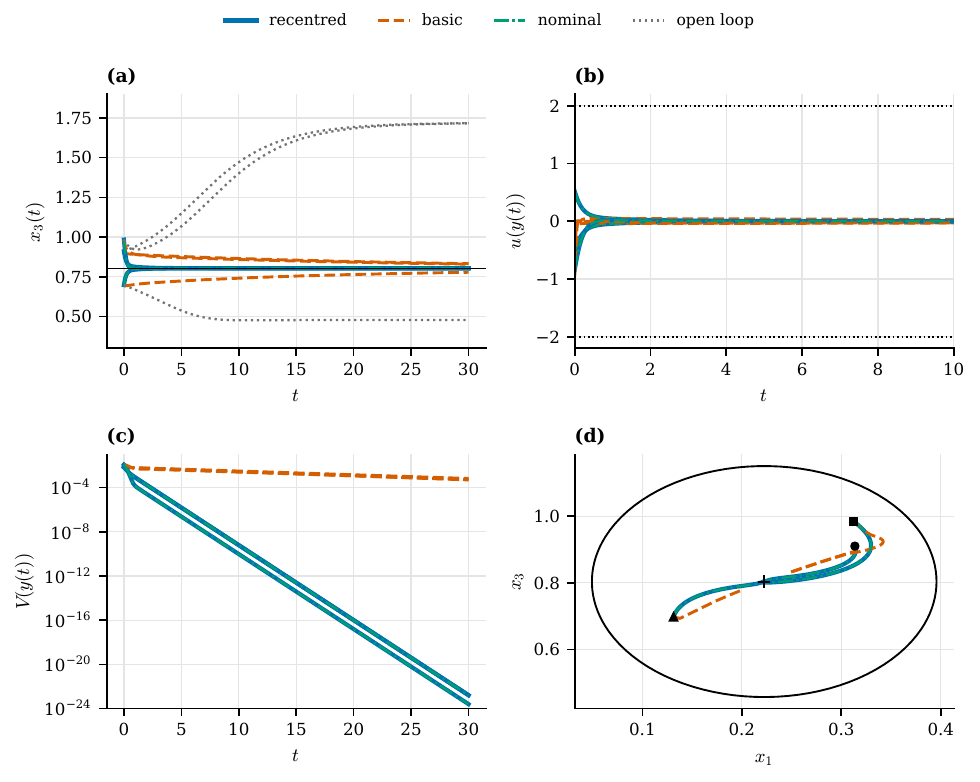}
\caption{HPA system with parameters \eqref{eq:hpa-parameters}. (a) Third state component under the three feedback laws and in open loop. The horizontal line marks $\xi_3$. (b) Inputs for the three feedback laws, with dotted bounds $\pm r$. (c) $V$ along the closed-loop trajectories. (d) Projection of these trajectories and $E_2+K$ onto the $(x_1,x_3)$-plane. Circle, triangle and square mark $+0.15v_u$, $-0.15v_u$ and $(0.09,-0.09,0.18)^T$ in shifted coordinates.}
\label{fig:hpa}
\end{figure}

Figure~\ref{fig:hpa} compares the basic law, the recentred law, the nominal law alone and the uncontrolled system from $y(0)=\pm0.15\,v_u$ and $y(0)=(0.09,-0.09,0.18)^T$ over $0\le t\le30$. All three states lie in $K$. The uncontrolled trajectories left $K$ and were within $0.01$ of $E_1$ or $E_3$ at $t=30$. At each sampled state along the three trajectories under the recentred feedback, $a+bu_0\le0$, so the correction was given by \eqref{eq:recentred-damping}. The nominal and recentred laws had nearly coincident trajectories and the same estimated decay rate of $\sqrt V$ to three decimal places, consistent with their common linearization (Table~\ref{tab:feedback-comparison}). For the basic law, $\abs{y(30)}$ ranged from $0.0386$ to $0.0443$. The sampled inputs in all three closed loops satisfied $\abs{u}<1$.

\begin{table}[htbp]
\centering
\caption{State norm at time $T$ and estimated exponential decay rate $\widehat\gamma$ of $\sqrt V$ over $[t_1,t_2]$. Entries give the rounded range across the five initial states of the pendulum and the three initial states of the HPA system.}
\label{tab:feedback-comparison}
\small
\begin{tabular}{llcc}
\toprule
System and observation times & Feedback & $\abs{y(T)}$ & $\widehat\gamma$\\
\midrule
Pendulum, $T=20$ & Basic & $[1.14,2.96]\times10^{-3}$ & $0.230$--$0.233$\\
$[t_1,t_2]=[6,10]$ & Recentred & $[0.89,11.25]\times10^{-8}$ & $0.842$--$0.897$\\
 & Nominal & $[0.99,16.23]\times10^{-8}$ & $0.832$--$0.894$\\
\midrule
HPA, $T=15$ & Basic & $[7.06,7.91]\times10^{-2}$ & $0.039$--$0.044$\\
$[t_1,t_2]=[10,15]$ & Recentred & $[2.84,7.27]\times10^{-7}$ & $0.782$\\
 & Nominal & $[2.84,7.27]\times10^{-7}$ & $0.782$\\
\bottomrule
\end{tabular}
\end{table}

\FloatBarrier
\section{Concluding remarks}\label{sec:conclusions}

Let $V$ be a CLF for a scalar input with bounds as in \eqref{eq:bounds}, and suppose $L_fV,L_gV\in C^1(\Omega)$. For every $k>0$ and $m>1$, the feedback \eqref{eq:control} is of class $C^1$ exactly when the extension by zero of $(L_fV)_+/L_gV$ is of class $C^1$. At regular zeros of $L_gV$ away from the equilibrium, unequal bounds preclude differentiability for $m=1$, whereas the gradient vanishes for $m>1$. At the equilibrium, under \eqref{eq:nondegenerate} and \eqref{eq:kernel-condition}, the first-order term in \eqref{eq:directional-derivative} for $m>1$ depends only on the matrices $A$, $P$ and the vector $g_0$. It is independent of the gain, the bounds and the exponent. In dimension at least two it is linear exactly when $A^TP+PA\preceq0$, in which case it vanishes.

For $m>1$ and two-sided bounds, recentring at an interior $C^1$ nominal feedback with $u_0(0)=0$ preserves admissibility and strict decrease away from zero. Under \eqref{eq:nondegenerate} and \eqref{eq:kernel-condition}, the criterion for differentiability at the origin involves the quadratic form $\widetilde Q$ of the nominal closed loop. If this form is negative definite, the local feedback gain $\nabla u_0(0)^T$ is preserved and the origin is exponentially stable. Under this strict inequality the feedback is of class $C^q$ near zero for each integer $1\le q<m$ for which $u_0,L_gV,r^\pm$ are of class $C^q$. Negative semidefiniteness of $\widetilde Q$ suffices for differentiability at the origin. As \resultpartref{Remark~}{rem:equilibrium}{iv} illustrates for $u_0=0$, the feedback may still fail to be differentiable at points arbitrarily close to the origin. For a one-sided interval, every differentiable admissible feedback with $u(0)=0$ has zero gradient at the origin.

Away from the equilibrium, the recentred feedback fails to be differentiable at every regular zero of $L_fV+u_0L_gV$ at which $L_gV\ne0$. For several inputs, the hyperbox formulas in \cite{leyva2013,leyva2014} provide a starting point. It remains to determine whether the criterion for continuous differentiability in \resultref{Theorem~}{thm:c1} and the formula for the directional derivative in \eqref{eq:directional-derivative} extend to this setting.

\section*{Use of artificial intelligence}
The authors used Codex (OpenAI) and Claude (Anthropic) to draft and revise the exposition, arguments, table and software, to check sources and to examine the arguments for possible errors. The authors retain responsibility for the mathematical content and the final manuscript.

\begingroup
\interlinepenalty=10000

\endgroup

\end{document}